\documentclass{article}

\usepackage[letterpaper, margin=1in]{geometry}
\usepackage{amsmath,amssymb}
\usepackage{graphicx}
\usepackage{booktabs}
\usepackage[shortlabels]{enumitem}
\usepackage[amsmath,thmmarks,framed]{ntheorem}
\usepackage{authblk}
\usepackage{xcolor}
\usepackage{alltt}
\definecolor{darkgreen}{rgb}{0.0,0.5,0.0}
\definecolor{leankeyword}{HTML}{CF222E}
\definecolor{leandefname}{HTML}{8250DF}
\definecolor{leannumeral}{HTML}{0550AE}
\usepackage[ruled,vlined,linesnumbered]{algorithm2e}
\DontPrintSemicolon
\SetArgSty{textnormal}
\SetCommentSty{textnormal}
\usepackage[hyphens]{url}
\AtBeginDocument{}
\AtBeginDocument{\setlength{\abovedisplayshortskip}{6pt plus 2pt minus 2pt}}
\usepackage[colorlinks,linkcolor=red,citecolor=darkgreen,urlcolor=blue]{hyperref}
\hypersetup{
  pdftitle={Computing Dirichlet's Primes: From Dirichlet's GRH to N\string^{o(1)}},
  pdfauthor={Xuda Ye}
}
\usepackage[numbers,square,comma,sort&compress]{natbib}
\usepackage{needspace}
\usepackage[section]{placeins}

\numberwithin{equation}{section}
\newtheorem{theorem}{Theorem}
\newtheorem{lemma}{Lemma}
\newtheorem{corollary}[theorem]{Corollary}
\newtheorem{oracle}{Oracle}
\theorembodyfont{\normalfont}
\newtheorem{definition}{Definition}
\newtheorem{remark}{Remark}
\newenvironment{proof}[1][Proof]{\par\medskip\noindent\textit{#1.}\ }{\unskip\nobreak\hfil\penalty50\hskip1em\hbox{}\nobreak\hfill$\square$\parfillskip=0pt\finalhyphendemerits=0\par\medskip}

\newcommand{\Le}{\leqslant}
\newcommand{\Ge}{\geqslant}
\newcommand{\D}{\mathrm{d}}
\newcommand{\Z}{\mathbb{Z}}
\newcommand{\Q}{\mathbb{Q}}
\newcommand{\R}{\mathbb{R}}
\newcommand{\C}{\mathbb{C}}
\newcommand{\F}{\mathbb{F}}
\newcommand{\ind}{\mathbf{1}}
\newcommand{\poly}{\operatorname{poly}}
\newcommand{\MZ}{M_{\Z}}
\newcommand{\leankw}[1]{\textcolor{leankeyword}{#1}}
\newcommand{\leandef}[1]{\textcolor{leandefname}{#1}}
\newcommand{\leannum}[1]{\textcolor{leannumeral}{#1}}

\title{Computing Dirichlet's Primes: From Dirichlet's GRH to $N^{o(1)}$}
\author{Xuda Ye}
\affil{Department of Mathematics, Purdue University, West Lafayette, IN 47907, USA}
\date{}

\begin{document}
\maketitle

\begin{abstract}
Given an integer $N \Ge 2$ of binary bit-length $M := \lfloor \log_2 N \rfloor + 1$ and an integer $1 \Le k < N$ coprime to $N$, we study deterministic multitape Turing machine (MTM) algorithms for computing Dirichlet's least prime $p(N, k) \equiv k \pmod N$; as a classical baseline under the Generalized Riemann Hypothesis for Dirichlet $L$-functions (Dirichlet GRH), we analyze a sequential Miller--Bach scan taking $O(N M^6)$ bit operations, hence $N^{1 + o(1)}$, in linear working space $O(M)$ bits. Invoking linear-edge Boolean tensor contraction at linear bit-precision as a contraction module, we compute $p(N, k)$ deterministically in
\begin{equation*}
  \text{time } 2^{O(M / \sqrt{\log M})} = N^{o(1)} \text{ bit operations}, \qquad
  \text{space } \poly(M) \text{ bits.}
\end{equation*}
The same linear-edge arithmetic and quadrature framework computes exact affine prime-pattern counts for any fixed number of affine forms in subexponential bit time and polynomial working space. All main results are formally verified in Lean~4 on Mathlib's multi-stack model under the stated interfaces.


\end{abstract}

\section{Introduction}
\label{sec:intro}

By Dirichlet's theorem \citep{dirichlet1837beweis}, every arithmetic progression $k + t N$ over $t \in \Z_{\Ge 0}$ with coprime integers $1 \Le k < N$ contains infinitely many primes. Let $p(N, k)$ denote the smallest prime satisfying $p(N, k) \equiv k \pmod N$, and write $M := \lfloor \log_2 N \rfloor + 1$ for the binary bit-length of $N$. Although \citet{linnik1944least,linnik1944least2} proved that $p(N, k)$ is bounded by a fixed power of $N$, computing $p(N, k)$ deterministically on a multitape Turing machine (MTM) faces two obstacles: the length of the search range in $t$, and the cost of certifying primality for each candidate.

Beyond its classical role in analytic number theory, locating small primes in prescribed residue classes arises across cryptography and computational algebra, with minimizing modulus size or specifying a canonical deterministic choice motivating $p(N, k)$ as a worst-case benchmark:
\begin{enumerate}
  \item \emph{Number-theoretic transforms and lattice-based cryptography.} Fast polynomial multiplication over $\F_p$ uses small primes for which $\F_p^\times$ contains a primitive $N$-th root of unity, namely $p \equiv 1 \pmod N$ \citep{pollard1971fast}. Such primes underpin number-theoretic transforms in software implementations of ring-LWE homomorphic encryption \citep{brakerski2014leveled,shoup2021arithmetic} and lattice-based post-quantum schemes such as Kyber/ML-KEM, Dilithium, and Falcon \citep{bos2018kyber,nist2024fips203,ducas2018dilithium,fouque2020falcon}. In these schemes, the root order available in $\F_p^\times$ determines the polynomial splitting over $\F_p$, and minimizing $p$ reduces arithmetic bit-width. For example, following the original Kyber modulus $p = 7681$ \citep{bos2018kyber}, NIST's ML-KEM standard specifies $p = 3329$ with a primitive $256$-th root so that $X^{256} + 1$ splits into $128$ quadratics \citep{nist2024fips203}.
  \item \emph{Isogeny-based cryptography and zero-knowledge proof systems.} Supersingular isogeny protocols such as CSIDH choose primes $p = 4 \prod_i \ell_i - 1$ for a finite set of small odd primes $\ell_i$, placing $p \equiv -1 \pmod{4 \prod_i \ell_i}$ \citep{castryck2018csidh}. Quaternion-based schemes such as SQISign impose combined congruences yielding smooth factors of $p^2 - 1$ \citep{defeo2020sqisign}. STARK constructions use structured evaluation domains \citep{bensasson2019scalable}; for its multiplicative domain, ethSTARK chooses a prime $p$ such that a large power of two divides $p - 1$ \citep{starkware2021ethstark}. Algebraic hashes such as Poseidon require $\gcd(\alpha, p - 1) = 1$ for a positive integer exponent $\alpha$ so that the power map $x \mapsto x^\alpha$ is bijective on $\F_p$ \citep{grassi2021poseidon}.
  \item \emph{Verifiable deterministic parameter generation.} Subgroups of prime order $q$ in $\F_p^\times$ require $q \mid (p - 1)$ \citep{schnorr1991efficient}. Standards such as the now-withdrawn FIPS~186-4 \citep{nist2013fips186} specify seed-based generation of DSA domain primes so that the seed and resulting counter can be retained for validation, reflecting the broader goal of avoiding opaque parameter choices \citep{bernstein2015manipulate}. Selecting the least admissible prime $p(N, k)$ provides a canonical minimal convention under a public congruence constraint.
  \item \emph{Splitting primes in computational number theory.} Algorithms for cyclotomic and quadratic number fields \citep{cohen1993course} and explicit Ramanujan graphs \citep{lubotzky1988ramanujan} require small auxiliary primes with prescribed splitting or Legendre-symbol behavior. In abelian settings, reciprocity translates such unramified conditions into a set of reduced residue classes modulo a conductor; without extra size restrictions, the least admissible prime is the minimum of $p(N, k)$ over those classes.
\end{enumerate}
Let $t^* := (p(N, k) - k) / N \in \Z_{\Ge 0}$ denote the stopping index of sequential search. Under a geometric waiting-time heuristic with local prime density $N / (\varphi(N) \log x)$ at scale $x$, where $\varphi$ denotes Euler's totient and $\log$ is natural, a random reduced class modulo $N$ has expected trial count $\mathbb{E}_k[t^* + 1] \approx (\varphi(N) / N) \log x$, predicting a typical least-prime scale and mean stopping index of order
\begin{equation*}
  p(N, k) \approx \varphi(N) \log N, \qquad
  \mathbb{E}_k[t^*] \approx \frac{\varphi(N)}{N} \log N \Le \log N.
\end{equation*}
This heuristic predicts rapid halting on typical inputs, and the central question is the worst-case deterministic complexity over coprime $(N, k)$ as $N \to \infty$.

Unconditionally, \citet{xylouris2018linnik} proves a peer-reviewed Linnik bound with exponent strictly below $5$, giving $p(N, k) \ll N^5$. Combining this bound with deterministic polynomial-time Agrawal--Kayal--Saxena (AKS) primality testing \citep{agrawal2004primes} and its refinement \citep{lenstra2019primality} yields a deterministic search bound of $N^{4 + o(1)}$. The recent preprint of \citet{naslund2026linnik} lowers Linnik's exponent to at most $3.99$, giving a sequential AKS time bound of $N^{2.99 + o(1)}$; we use \citet{xylouris2018linnik} in our proofs. Under the Generalized Riemann Hypothesis for Dirichlet $L$-functions (Dirichlet GRH), \citet{bach1996explicit} and \citet{lamzouri2015conditional} tighten the search horizon to roughly $N^2 (\log N)^2$, while the deterministic primality test of \citet{miller1976riemann} and \citet{bach1990explicit} certifies each candidate in polynomial time in $M$. Even with Dirichlet GRH, however, the worst-case upper bound for sequential testing remains $N^{1 + o(1)}$, because $O(N (\log N)^2)$ candidates lie below this ceiling.

This paper studies two complementary deterministic MTM algorithms for $p(N, k)$ and extends the underlying tensor-contraction framework to exact affine prime-pattern counting. We package Dirichlet GRH \citep[cf.][]{grh2026lean} and the constructive linear-precision Boolean tensor contraction algorithm of \citet[Appendix~D, Theorem~D.1]{openai2026eth} as named Oracles~\ref{ora:grh} and~\ref{ora:btn}, invoking the latter as a standalone contraction module and tracking explicitly which oracle each construction uses. While \citet{grh2026lean} report a machine-checked Lean~4 formalization of Dirichlet GRH and \citet{openai2026eth} provides a Lean~4 formalization of exact counting for bounded-width conjunctive normal form (CNF) formulas at a weaker quantitative exponent, our algorithmic bounds and Lean~4 proofs treat Oracles~\ref{ora:grh} and~\ref{ora:btn} as explicit mathematical interfaces.

As a classical baseline combining prior GRH bounds \citep{miller1976riemann,bach1990explicit,bach1996explicit,lamzouri2015conditional} with segmented sieving and linear-space tape multiplication \citep{openai2026tapes}, we analyze the sequential Miller--Bach scan (Algorithms~\ref{alg:grh-ap} and~\ref{alg:miller-bach}, Theorem~\ref{thm:grh-ap}) and report an instrumented C++ word-tape benchmark. For any fixed logarithmic savings exponent $0 \Le \kappa < 1/2$ of linear-space $M$-bit MTM integer multiplication, this baseline runs in $O_\kappa(N M^6 / (\log M)^\kappa)$ bit operations, hence $N^{1 + o(1)}$, and in linear working space $O(M)$ bits.

Our main algorithmic contribution (Algorithm~\ref{alg:btn-ap}, Theorem~\ref{thm:btn-ap}) improves upon the $N^{1 + o(1)}$ sequential-scan upper bound using Oracle~\ref{ora:btn} alone, computing $p(N, k)$ deterministically in
\begin{equation*}
  \text{time } 2^{O(M / \sqrt{\log M})} = N^{o(1)} \text{ bit operations}, \qquad
  \text{space } \poly(M) \text{ bits.}
\end{equation*}
We replace candidate-by-candidate search by binary search over a monotone prime-power filter. Evaluating the filter adapts linear-edge fast Fourier transform (FFT) multiplication \citep{akshima2026ecdl} and extends the Cauchy-kernel Ramanujan-sum quadrature of \citet{ni2026prime} to linear-edge Boolean tensor networks. A Chinese Remainder Theorem (CRT) block-grouped matrix chain then keeps every contraction call within the linear modulus precision $P = O(s)$ required by Oracle~\ref{ora:btn}, where $2^P$ is the ring modulus and $s$ is the network size parameter. Choosing a fixed bounded-exponent filter annihilates every proper prime power of exponent $2$ through $6$ while preserving primes with unit weight and keeping the edge count strictly linear. By CRT root counting, the skip count of surviving prime powers below Xylouris's horizon is $2^{o(M / \sqrt{\log M})}$, absorbed into the time bound.

We also extend this framework via an $O(M)$-edge exact powering gadget to $r \Ge 1$ coupled affine forms $a_1 n + b_1, \dotsc, a_r n + b_r$ over $1 \Le n \Le N$, with $a = (a_1, \dotsc, a_r) \in \Z_{> 0}^r$, $b = (b_1, \dotsc, b_r) \in \Z^r$, $N \Ge 1$, and height $M \Ge 3$ obeying $\max_{1 \Le i \Le r} (a_i N + |b_i|) \Le 2^M$. Define the affine prime-pattern count by
\begin{equation*}
  \pi_{a, b}(N) := \#\bigl\{1 \Le n \Le N : a_1 n + b_1, \dotsc, a_r n + b_r \text{ are all prime}\bigr\}.
\end{equation*}
Under Oracle~\ref{ora:btn}, Theorem~\ref{thm:affine} gives a deterministic MTM computing $\pi_{a, b}(N)$ in
\begin{equation*}
  \text{time } 2^{O(M / \sqrt{\log M})} = 2^{o(M)} \text{ bit operations}, \qquad
  \text{space } \poly(M) \text{ bits,}
\end{equation*}
with implied constants depending only on fixed $r$. This yields uniform-modulus prime counting in progressions $\pi(N; q, k)$ in Corollary~\ref{cor:pi-ap}, fixed prime $r$-tuples with dyadic search in Corollary~\ref{cor:twin}, and Goldbach prefix counts $G(N; N_0)$ of prime pairs summing to even $N$ with smaller prime at most $N_0 \Le \lfloor N / 2 \rfloor$, together with minimal-pair search in Corollary~\ref{cor:goldbach}.

\section{Related work}
\label{sec:related}

Table~\ref{tab:comparison} lists prior deterministic MTM bounds for computing $p(N, k)$ alongside Theorems~\ref{thm:grh-ap} and~\ref{thm:btn-ap}.

\begin{table}[!htb]
\centering
\small
\setlength{\tabcolsep}{4.8pt}
\renewcommand{\arraystretch}{1.24}
\begin{tabular}{@{}llll@{}}
\toprule
\textbf{Method} & \textbf{Oracle} & \textbf{Bit time} & \textbf{Working space} \\
\midrule
Unconditional search \citep{xylouris2018linnik,agrawal2004primes} & None & $N^{4 + o(1)}$ & $\poly(M)$ \\
GRH search \citep{miller1976riemann,bach1990explicit,bach1996explicit,lamzouri2015conditional} & Oracle~\ref{ora:grh} & $N^{1 + o(1)}$ & $\poly(M)$ \\
\midrule
Algorithm~\ref{alg:grh-ap} (Theorem~\ref{thm:grh-ap}) & Oracle~\ref{ora:grh} & $O_\kappa(N M^6 / (\log M)^\kappa)$ & $O(M)$ \\
Algorithm~\ref{alg:btn-ap} (Theorem~\ref{thm:btn-ap}) & Oracle~\ref{ora:btn} & $2^{O(M / \sqrt{\log M})}$ & $\poly(M)$ \\
\bottomrule
\end{tabular}
\caption{Deterministic MTM bit-time and working-space bounds for computing $p(N, k)$: prior unconditional and GRH-conditional baselines (rows~1--2) and Theorems~\ref{thm:grh-ap} and~\ref{thm:btn-ap} (rows~3--4).}
\label{tab:comparison}
\end{table}

For deterministic prime finding and exact prime counting, \citet{tao2012deterministic} studied deterministic methods for locating primes in dyadic intervals $(N, 2 N]$. In their original computational models, the combinatorial Meissel--Lehmer algorithms of \citet{lagarias1985computing} and \citet{deleglise1996computing} compute $\pi(N)$ in $N^{2/3 + o(1)}$ time, measured in word-RAM arithmetic operations in \citet{lagarias1985computing}. The analytic method of \citet{lagarias1987computing} uses $N^{1/2 + o(1)}$ bit operations in a bit-cost random-access model. For a fixed modulus $q$, \citet{deleglise2004counting} extended combinatorial counting to compute $\pi(N; q, k)$ in $O\bigl(N^{2/3} / (\log N)^2\bigr)$ operations for a single reduced class and $O\bigl(\varphi(q) N^{2/3} / (\log N)^2\bigr)$ operations across all $\varphi(q)$ reduced classes. For $1 \Le k \Le q$ with $q \Le N$, direct AKS primality testing \citep{agrawal2004primes} along $k + t q \Le N$ takes $(1 + N / q) N^{o(1)}$ bit time; for $q > N$ and $1 \Le k \Le q$, returning $0$ if $k > N$ and testing $k$ via AKS otherwise takes $N^{o(1)} + \poly(\log q)$ bit time.

Using Anthropic's subexponential counting engine \citep{anthropic2026sat} and the counting-package interface of \citet{tulsyan2026parity}, \citet{ni2026prime} gave deterministic $2^{O(M / \sqrt{\log M})}$-time algorithms for $\pi(N)$, finding a prime in $(N, 2 N]$, Mertens summation, and counting primes in a fixed arithmetic progression \citep[Corollary~10.5]{ni2026prime}. That construction uses the prime indicator $\ind_{\{n \text{ prime}\}} = -\mu(n) \Lambda(n) / \log n$ for $n \Ge 2$, where $\ind$, $\mu$, and $\Lambda$ denote the indicator, M\"obius, and von Mangoldt functions of Section~\ref{sec:notation}, together with the congruence constraint $n = q z + r_0$ for a canonical residue $r_0 \in [0, q - 1]$ and integer $z \Ge 0$. Moreover, \citet[Theorem~10.4]{ni2026prime} handles integer-valued totals of a fixed number of admissible sums with polynomial-time-generated, constant-size arithmetic descriptions. Specializing that result by encoding input parameters and coupling a fixed number of prime kernels yields the same subexponential time exponent for uniform progressions, fixed-arity affine counts, and, via Linnik's bound and binary search, least primes. Concurrently, \citet{tulsyan2026twins} coupled two copies of the prime kernel of \citet{ni2026prime} under Anthropic's engine to obtain $2^{O(M / \sqrt{\log M})}$ time for twin primes, with a recorded Lean~4 twin-prime theorem and written extensions to fixed constellations and ordered Goldbach counts $R(N)$. For even $N$, the unordered count $G(N) := G(N; \lfloor N / 2 \rfloor)$ of Corollary~\ref{cor:goldbach} satisfies
\begin{equation*}
  G(N) = \frac{R(N) + \ind_{\{N / 2 \text{ prime}\}}}{2}.
\end{equation*}
Using OpenAI's linear-precision contraction theorem as Oracle~\ref{ora:btn} \citep{openai2026eth}, Section~\ref{sec:btn-ap} develops an explicit $\poly(M)$-space direct bounded-exponent filter and CRT-skipping algorithm for $p(N, k)$. For each fixed arity $r \Ge 1$ and height bound $2^M$, Section~\ref{sec:counting} gives $\poly(M)$-space, $2^{O(M / \sqrt{\log M})}$-time linear-precision CRT constructions for weighted prime-power correlations and exact affine counts $\pi_{a, b}(N)$, plus uniform $\pi(N; q, k)$ in Corollary~\ref{cor:pi-ap} and Goldbach prefix search.

Algorithm~\ref{alg:grh-ap} uses only elementary arithmetic and Oracle~\ref{ora:grh}, achieves linear working space $O(M)$ bits, and executes directly, with measured schoolbook performance reported in Section~\ref{subsec:grh-num}; yet the GRH ceiling $O(N^2 (\log N)^2)$ only yields an $N^{1 + o(1)}$ worst-case upper bound for sequential scanning. \mbox{Algorithm~\ref{alg:btn-ap}} invokes Oracle~\ref{ora:btn} as a contraction module to lower the worst-case time bound to $2^{O(M / \sqrt{\log M})} = N^{o(1)}$ in $\poly(M)$ space without invoking Oracle~\ref{ora:grh}, while instantiating Oracle~\ref{ora:btn} via the constructive procedure of \citet[Appendix~D]{openai2026eth} still carries large unquantified constants and asymptotic parameter thresholds.

With $M = \lfloor \log_2 N \rfloor + 1$, the same linear-edge gadgets of Section~\ref{sec:engine}, without logarithmic weights or M\"obius inversion, also compute in bit time $2^{O(M / \sqrt{\log M})}$ and $\poly(M)$ space via Oracle~\ref{ora:btn} the multiplicative sums
\begin{equation*}
  \sum_{d \Le N} \mu(d), \qquad
  \sum_{d^2 m \Le N} \mu(d), \qquad
  \sum_{d m \Le N} 1, \qquad
  \sum_{d \Le N} \varphi(d),
\end{equation*}
where $d, m \in \Z_{\Ge 1}$ are positive integers, giving the Mertens \citep{deleglise1996mertens,helfgott2023mertens,ni2026prime}, squarefree, divisor \citep{tulsyan2026class,li2026divisor}, and totient summatory functions. For space reasons we omit formal proofs and only sketch the reductions. Separate the $d = 1$ boundary terms $1$, $N$, $N$, and $1$, respectively. For $d \Ge 2$, the Mertens and squarefree sums evaluate the phase $e^{2 \pi i h / d}$ with $i = \sqrt{-1}$ over coprime $1 \Le h < d$ via unique bounded B\'ezout witnesses from Lemmas~\ref{lem:bezout} and~\ref{lem:quad-decomp}, while the totient sum counts those same unweighted witnesses. The constraints $d^2 m \Le N$ and $d m \Le N$ use bounded multiplication gadgets from Lemma~\ref{lem:fft-mul}, and the divisor sum needs only a single unweighted contraction at $O(M)$ precision.

\section{Notation and computational model}
\label{sec:notation}

Unless stated otherwise, $N \Ge 2$ is the primary integer input and $M := \lfloor \log_2 N \rfloor + 1$ is its binary bit-length. For coprime integers $1 \Le k < N$, we write $p(N, k)$ for the least prime satisfying $p(N, k) \equiv k \pmod N$. All logarithms are natural unless a base is written explicitly. Euler's totient is denoted by $\varphi(m)$, the M\"obius function by $\mu(m)$, the von Mangoldt function by $\Lambda(m)$, the prime counting function by $\pi(x)$, and the indicator of a condition $E$ by $\ind_E$.

We write $O(\cdot)$, $\Omega(\cdot)$, $\Theta(\cdot)$, $o(\cdot)$, $\ll$, and $\asymp$ for standard asymptotic bounds and $\poly(M)$ for a quantity bounded by a fixed polynomial in $M$, with a subscript on $O(\cdot)$ recording the permitted dependence of the implied constant. We analyze all algorithms on the following deterministic computational model.

\begin{definition}
\label{def:mtm}
A deterministic multitape Turing machine (MTM) has a fixed finite alphabet and a fixed number of two-way infinite one-dimensional tapes, consisting of a read-only input tape receiving integer inputs in canonical binary, read-write work tapes, and a write-only output tape. Time complexity is the worst-case number of steps until halting, called bit time or bit operations, and working space is the worst-case number of visited work-tape cells, measured in bits up to an alphabet-dependent constant.
\end{definition}

For integers $L \Ge 2$, let $\MZ(L)$ denote a regular upper bound on the worst-case deterministic MTM bit time to multiply two $L$-bit integers in linear working space $O(L)$ bits, with $\MZ(L) / L$ non-decreasing and
\begin{equation}
\label{eq:mul-cost}
  \MZ(L) = O_\kappa\bigl(L (\log L)^{1 - \kappa}\bigr), \qquad 0 \Le \kappa < \frac{1}{2}.
\end{equation}
Here \eqref{eq:mul-cost} is Lean~4 verified for every fixed $\kappa < 1/2$ by \citet{openai2026tapes} with worst-case time $L (1 + \log L)^{1/2 + o(1)}$, visited-cell space $O(L)$, and an implied constant depending on $\kappa$; the endpoint $\kappa = 1/2$ is not established there. For time bounds alone on Mathlib's finite multi-stack machine model, \citet{platypii2026lean} independently verifies $\kappa = 4223103985 / 2^{46}$ in Lean~4. For any fixed integer $c \Ge 1$, splitting $c L$-bit operands into $c$ blocks of $L$ bits multiplies them in $O(c L)$ space via $c^2$ calls to $L$-bit multiplication, so without loss of generality
\begin{equation}
\label{eq:mul-scale}
  \MZ(c L) \Le c^2 \MZ(L) + O(c^3 L) = O\bigl(\MZ(L)\bigr).
\end{equation}
Standard MTM subroutines \citep{schonhage1994fast} use $O(L)$ bits of space on $L$-bit operands: division with remainder and Barrett reduction take $O(\MZ(L))$ bit operations, Euclidean greatest common divisors and modular inverses take $O(\MZ(L) \log L)$ bit operations, and modular exponentiation $a^e \bmod n$ for $0 \Le a, e < n < 2^L$ takes $O(L \cdot \MZ(L))$ bit operations.

\section{Classical deterministic algorithm via Dirichlet GRH}
\label{sec:grh}

\subsection{Sequential Miller--Bach search and complexity}
\label{subsec:grh-search}

To establish the classical $N^{1 + o(1)}$ upper-bound baseline, we invoke Dirichlet GRH as an analytic oracle and analyze the sequential Miller--Bach scan obtained directly by combining prior GRH bounds with segmented sieving and linear-space MTM integer multiplication.

\begin{oracle}[GRH]
\label{ora:grh}
For every primitive Dirichlet character $\chi$, every nontrivial zero $\rho$ with $0 < \operatorname{Re}(\rho) < 1$ of the Dirichlet $L$-function $L(s, \chi)$ over $\Q$ satisfies $\operatorname{Re}(\rho) = 1/2$. In particular, every nontrivial zero $\rho$ of the Riemann zeta function $\zeta(s)$ with $0 < \operatorname{Re}(\rho) < 1$ satisfies $\operatorname{Re}(\rho) = 1/2$ \citep[cf.][]{grh2026lean}.
\end{oracle}

Two classical consequences of Oracle~\ref{ora:grh} govern the search for $p(N, k)$. For all coprime integers $1 \Le k < N$ with $N \Ge 2$, \citet{bach1996explicit} establish the explicit bound $p(N, k) < 2 (N \log N)^2$, and for $N > 3$, \citet{lamzouri2015conditional} tighten this to the explicit bound
\begin{equation}
\label{eq:grh-linnik}
  p(N, k) \Le \bigl(\varphi(N) \log N\bigr)^2.
\end{equation}
In addition, by \citet{miller1976riemann} and \citet{bach1990explicit}, for every odd composite integer $n > 2$, the bases $a \in (\Z / n \Z)^\times$ passing the strong probable prime test modulo $n$ lie inside a proper subgroup of $(\Z / n \Z)^\times$, and every proper subgroup is multiplicatively closed and omits a positive integer below $2 (\log n)^2$. Because the least prime factor $p \mid n$ satisfies $p \Le \sqrt{n} < n - 1$ and is not represented in $(\Z / n \Z)^\times$, the least positive integer $q$ not represented in that subgroup is a prime obeying $q \Le \min\bigl(n - 1, \lceil 2 (\log n)^2 \rceil\bigr)$ that either divides $n$ or lies in $(\Z / n \Z)^\times$ outside the subgroup. Consequently, an odd integer $n > 2$ is prime if and only if every prime $q \Le \min\bigl(n - 1, \lceil 2 (\log n)^2 \rceil\bigr)$ obeys $q \nmid n$ and passes the strong probable prime test modulo $n$.

\begin{figure}[!t]
\centering
\includegraphics[width=\linewidth]{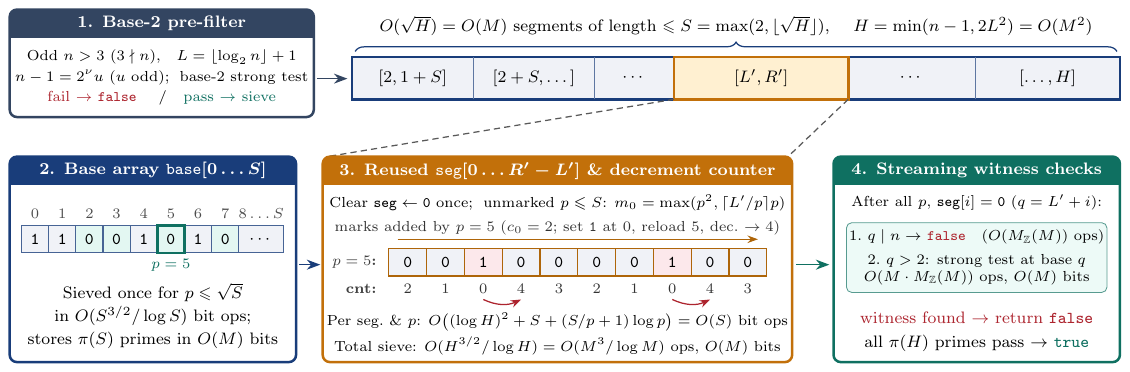}
\caption{Linear-space Miller--Bach certification in Algorithm~\ref{alg:miller-bach} (with candidate bit-length $L = O(M)$ in Algorithm~\ref{alg:grh-ap}): base-$2$ pre-filter, partition of $[2, H]$ into $O(\sqrt{H}) = O(M)$ segments, $O(M)$-bit base-prime and reused segment arrays with one decrement-counter pass per base prime ($p = 5$, initial offset \mbox{$c_0 := m_0 - L' = 2$}), and streaming witness checks.}
\label{fig:grh-search}
\end{figure}

Algorithms~\ref{alg:grh-ap} and~\ref{alg:miller-bach} assemble these prior bounds directly into a strict linear-space MTM scan of $n = k + t N$. For a candidate $n > 3$ of bit-length $L := \lfloor \log_2 n \rfloor + 1$, Algorithm~\ref{alg:miller-bach} pairs a base-$2$ strong probable-prime filter with a linear-space segmented sieve over $[2, H]$, where $\widetilde{H} = 2 L^2$ or a tighter valid integer cutoff, $H = \min(n - 1, \widetilde{H})$, and the segment length is $S = \max(2, \lfloor \sqrt{H} \rfloor)$. Multiples in each segment are marked by a linear scan with a binary decrement counter. Figure~\ref{fig:grh-search} illustrates the linear-space segmented sieve and streaming witness certification of Algorithm~\ref{alg:miller-bach}.

\begin{algorithm}[!htb]
\caption{Classical sequential GRH scan for $p(N, k)$ in linear space}
\label{alg:grh-ap}
\KwIn{Coprime integers $1 \Le k < N$ with $N \Ge 2$.}
\KwOut{Least prime $p(N, k) \equiv k \pmod N$.}
$n \gets k$\;
\While{\texttt{true}}{
  \lIf{$n \in \{2, 3\}$}{\Return{$n$}}
  \If{$n > 3$, $2 \nmid n$, and $3 \nmid n$}{
    \lIf{Algorithm~\ref{alg:miller-bach} returns \texttt{true} on $n$}{\Return{$n$}}
  }
  $n \gets n + N$\;
}
\end{algorithm}

\begin{algorithm}[!t]
\caption{Linear-space Miller--Bach certification via segmented sieving \citep{miller1976riemann,bach1990explicit}}
\label{alg:miller-bach}
\KwIn{Odd integer $n > 3$ with $3 \nmid n$.}
\KwOut{\texttt{true} if $n$ is prime under Oracle~\ref{ora:grh}, and \texttt{false} otherwise.}
Write $n - 1 = 2^\nu u$ with $\nu \Ge 1$ and $u$ odd\;
\If{$2^u \not\equiv 1 \pmod n$ and successive squarings $2^{2^j u} \not\equiv -1 \pmod n$ for all $0 \Le j < \nu$}{
  \Return{\texttt{false}}\;
}
$L \gets \lfloor \log_2 n \rfloor + 1$, \ $\widetilde{H} \gets 2 L^2$ (or any integer $\widetilde{H} \in \bigl[\lceil 2 (\log n)^2 \rceil, 2 L^2\bigr]$ in $O(L)$ time and space)\;
$H \gets \min\bigl(n - 1, \widetilde{H}\bigr)$, \quad $S \gets \max\bigl(2, \lfloor \sqrt{H} \rfloor\bigr)$\;
Initialize a bit array $\texttt{base}[0 \dots S]$ to $\texttt{0}$ and set $\texttt{base}[0] \gets \texttt{1}$, $\texttt{base}[1] \gets \texttt{1}$\;
\For{$p \gets 2$ \KwTo $\lfloor \sqrt{S} \rfloor$}{
  \If{$\texttt{base}[p] = \texttt{0}$}{
    Mark $\texttt{base}[m] \gets \texttt{1}$ for $m = p^2, p^2 + p, \dotsc \Le S$ via a linear-scan decrement counter\;
  }
}
\For{$L' \gets 2, 2 + S, 2 + 2 S, \dotsc \Le H$}{
  $R' \gets \min(H, L' + S - 1)$ and clear a bit array $\texttt{seg}[0 \dots R' - L']$ to $\texttt{0}$\;
  \For{$p \gets 2$ \KwTo $S$}{
    \If{$\texttt{base}[p] = \texttt{0}$}{
      $m_0 \gets \max\bigl(p^2, \lceil L' / p \rceil p\bigr)$\;
      Mark $\texttt{seg}[m - L'] \gets \texttt{1}$ for $m = m_0, m_0 + p, \dotsc \Le R'$ via a linear-scan decrement counter\;
    }
  }
  \For{$i \gets 0$ \KwTo $R' - L'$}{
    \If{$\texttt{seg}[i] = \texttt{0}$}{
      $q \gets L' + i$\;
      \lIf{$q \mid n$}{\Return{\texttt{false}}}
      \If{$q > 2$, $q^u \not\equiv 1 \pmod n$, and $q^{2^j u} \not\equiv -1 \pmod n$ for all $0 \Le j < \nu$}{
        \Return{\texttt{false}}\;
      }
    }
  }
}
\Return{\texttt{true}}\;
\end{algorithm}

\needspace{6\baselineskip}
\begin{theorem}
\label{thm:grh-ap}
Under Oracle~\ref{ora:grh}, for any fixed multiplication exponent $0 \Le \kappa < 1/2$ as in \eqref{eq:mul-cost}, Algorithm~\ref{alg:grh-ap} computes $p(N, k)$ for coprime integers $1 \Le k < N$ with $N \Ge 2$ on a deterministic MTM with worst-case cost
\begin{equation}
\label{eq:grh-time}
  \text{time } O\biggl(\frac{N M^5}{\log M} \, \MZ(M)\biggr) = O_\kappa\biggl(\frac{N M^6}{(\log M)^\kappa}\biggr) \text{ bit operations}, \qquad
  \text{space } O(M) \text{ bits.}
\end{equation}
In particular, its worst-case bit time is at most $N^{1 + o(1)}$.
\end{theorem}

\begin{proof}[Proof of Theorem~\ref{thm:grh-ap}]
Correctness follows directly from Oracle~\ref{ora:grh}. Every candidate $n = k + t N$ for $t = 0, 1, \dotsc$ is examined in strictly increasing order, with $n \in \{1, 2, 3\}$ and even or $3$-divisible values guarded explicitly.

For each odd candidate $n > 3$, reading its binary bit-length $L := \lfloor \log_2 n \rfloor + 1$ takes $O(L) = O(M)$ bit time, or can be maintained incrementally by the scan. Since $n < 2^L$ implies $\log n < L \log 2 < L$, the explicit integer choice $\widetilde{H} := 2 L^2$ satisfies
\begin{equation*}
  \lceil 2 (\log n)^2 \rceil \Le \widetilde{H} = 2 L^2 = O(M^2),
\end{equation*}
computed in $O(L + (\log M)^2) = O(M)$ time and $O(\log M)$ space; any cutoff $\widetilde{H}$ obeying $\lceil 2 (\log n)^2 \rceil \Le \widetilde{H} \Le 2 L^2$ and computable in $O(M)$ time and space gives the same bounds. Setting $H := \min(n - 1, \widetilde{H})$ gives
\begin{equation*}
  \min\bigl(n - 1, \lceil 2 (\log n)^2 \rceil\bigr) \Le H \Le n - 1,
\end{equation*}
so every prime $q \Le H$ satisfies $q < n$, and by \citet{miller1976riemann} and \citet{bach1990explicit}, an odd integer $n > 3$ with $3 \nmid n$ passes Algorithm~\ref{alg:miller-bach} if and only if $n$ is prime. By $p(N, k) < 2 (N \log N)^2$ for all $N \Ge 2$ \citep{bach1996explicit}, tightened to \eqref{eq:grh-linnik} for $N > 3$, the scan halts at $t^* = (p(N, k) - k) / N$ with
\begin{equation}
\label{eq:grh-t-bound}
  t^* \Le \frac{p(N, k)}{N} = O\bigl(N M^2\bigr), \qquad \log p(N, k) = O(M).
\end{equation}

Each tested candidate $n \Le p(N, k)$ has bit-length $L = O(M)$ and Bach horizon $H = O(M^2)$. To generate all primes $q \Le H$, Algorithm~\ref{alg:miller-bach} first sieves the base primes $p \Le S = \max(2, \lfloor \sqrt{H} \rfloor) = O(M)$ in a bit array of length $S + 1 = O(M)$ by running the linear-scan decrement counter for each of the $\pi(\sqrt{S}) = O(\sqrt{S} / \log S)$ primes $p \Le \sqrt{S}$. This base sieve takes $O(S^{3/2} / \log S)$ bit operations and stores all $\pi(S) = O(\sqrt{H} / \log H)$ base primes implicitly in $O(M)$ bits. Next it partitions $[2, H]$ into $O(\sqrt{H}) = O(M)$ segments $[L', R']$ of length at most $S$. On each segment, scanning the base array takes $O(S)$ steps. For each base prime $p \Le S$, computing $m_0 = \max(p^2, \lceil L' / p \rceil p)$ on $O(\log H)$-bit operands takes $O((\log H)^2)$ bit time. If $m_0 > R'$, the prime $p$ is skipped; otherwise, multiples are marked in one linear scan via a binary decrement counter initialized to $m_0 - L'$ with a moving most-significant-bit (MSB) marker for zero detection, marking at zero, reloading $p$, and decrementing on every advance including the step leaving a marked cell. This scan takes amortized $O(1)$ transitions per step plus at most $\lfloor S / p \rfloor + 1$ counter reloads of $p$ at cost $O(\log p)$, totaling
\begin{equation*}
  O\bigl((\log H)^2\bigr) + O(S) + O\bigl((S / p + 1) \log p\bigr) = O(S) = O(\sqrt{H}).
\end{equation*}
By the prime number theorem \citep{montgomery2007multiplicative}, the total prime-generation cost and count of tested bases satisfy
\begin{equation*}
  O(\sqrt{H}) \cdot \pi(\sqrt{H}) \cdot O(\sqrt{H}) = O\biggl(\frac{H^{3/2}}{\log H}\biggr) = O\biggl(\frac{M^3}{\log M}\biggr), \qquad
  \pi(H) = O\biggl(\frac{M^2}{\log M}\biggr),
\end{equation*}
using $O(M)$ bits of space. By \eqref{eq:mul-scale}, each divisibility check $q \mid n$ takes $O(\MZ(L)) = O(\MZ(M))$ bit operations, and each strong probable prime test performs one modular exponentiation plus at most $\nu - 1 < L$ modular squarings modulo an $L$-bit integer in $O(L \cdot \MZ(L)) = O(M \cdot \MZ(M))$ bit operations and $O(M)$ bits of space. Since $\MZ(M) = \Omega(M)$, \eqref{eq:mul-cost} bounds the single-candidate work in $O(M)$ space by
\begin{equation}
\label{eq:miller-single}
  O\biggl(\frac{M^3}{\log M} + \frac{M^2}{\log M} \cdot M \cdot \MZ(M)\biggr) = O\biggl(\frac{M^3}{\log M} \, \MZ(M)\biggr) = O_\kappa\biggl(\frac{M^4}{(\log M)^\kappa}\biggr) \text{ bit operations.}
\end{equation}
Multiplying the $t^* + 1 = O(N M^2)$ candidates from \eqref{eq:grh-t-bound} by \eqref{eq:miller-single} establishes \eqref{eq:grh-time}.
\end{proof}

\begin{remark}
\label{rem:grh-linear-barrier}
Lowering the worst-case time bound in \eqref{eq:grh-time} to $O(N^{1 - \delta})$ for some $\delta > 0$ via standard classical techniques under Oracle~\ref{ora:grh} alone encounters several obstacles at the GRH search ceiling $X \asymp N^2 M^2$. Although $X$ is an upper bound rather than a lower bound on $p(N, k)$, bounding the sequential scan in the worst case charges for candidates up to $X$. At this ceiling, the candidate count $X / N \asymp N M^2$ exceeds the classical square-root scale $\sqrt{X} \asymp N M$ of analytic prime counting \citep{lagarias1987computing} and Odlyzko's deterministic prime-finding observation \citep{tao2012deterministic} by a factor of $M$. Standard methods do not readily convert the $1 / N$ progression thinning into sublinear-in-$N$ worst-case time. Analytic prime counting modulo $N$ averages over $\varphi(N)$ Dirichlet characters while the Hurwitz zeta function lacks an Euler product. Combinatorial Meissel--Lehmer and bilinear decompositions \citep{lagarias1985computing,deleglise1996computing,deleglise2004counting} sum over varying residue classes $k p^{-1} \bmod N$ in $(\Z / N \Z)^\times$ for primes $p \Le \sqrt{X}$ with $p \nmid N$, since primes dividing $N$ cannot divide candidates in a reduced class. Likewise, batch or multipoint-evaluation methods face $O(X / N)$ distinct moduli $k + t N$, and certifying $p(N, k)$ as the least prime requires ruling out all smaller candidates in the progression. Two natural routes to improving upon the $N^{1 + o(1)}$ bound of Theorem~\ref{thm:grh-ap} without Oracle~\ref{ora:btn} are obtaining a sharper upper bound $p(N, k) \ll N^{2 - \delta}$ beyond Dirichlet GRH, or beating the square-root barrier for counting in progressions.
\end{remark}

\FloatBarrier
\needspace{7\baselineskip}
\subsection{Miller--Bach scans on dyadic moduli}
\label{subsec:grh-num}

We benchmark Algorithms~\ref{alg:grh-ap} and~\ref{alg:miller-bach} across $128$ dyadic moduli $N = 2^m$ for $m = 8, 16, \dotsc, 1024$ with bit-length $M = m + 1$. For each modulus, we draw $32$ distinct odd residues $k \in (\Z / N \Z)^\times$ uniformly at random using the fixed pseudorandom seed \texttt{20261208}, giving $4{,}096$ runs in total. In Algorithm~\ref{alg:miller-bach}, rather than using $\widetilde{H} = 2 L^2$ with $L := \lfloor \log_2 n \rfloor + 1$, the C++ benchmark uses a tighter valid integer cutoff $\widetilde{H}_{\mathrm{log}}(n) \in [\lceil 2 (\log n)^2 \rceil, 2 L^2]$. It bounds the normalized significand from above with at most $32$ leading bits, evaluates the logarithm bound in $48$-bit-fraction Q48 fixed point, and rounds upward to $32$-bit-fraction Q32 before squaring. Comparing the mathematical cutoffs $2 L^2$ and $2 (\log n)^2$ yields a limiting prime-base ratio of $1 / (\log 2)^2 \approx 2.08\times$ by the prime number theorem. Writing $H_{\mathrm{final}} := \min\bigl(p - 1, \widetilde{H}_{\mathrm{log}}(p)\bigr)$ at each returned prime $p$, and denoting by $L_i := \lfloor \log_2 p_i \rfloor + 1$ and $H_{\mathrm{final}, i}$ the corresponding values for the $32$ returned primes $p_1, \dotsc, p_{32}$ at $M = 1025$, the mean prime-base cutoff ratio satisfies
\begin{equation*}
  \frac{1}{32} \sum_{i = 1}^{32} \frac{\pi\bigl(\min(p_i - 1, 2 L_i^2)\bigr)}{\pi(H_{\mathrm{final}, i})} \approx 1.970,
\end{equation*}
with both cutoffs obeying the Miller--Bach witness condition and $O(M^2)$ asymptotics.

For implementation simplicity over $M \Le 1025$, we write a $64$-bit word-packed C++20 benchmark using schoolbook multiplication via $64$-bit Montgomery squaring and $O(M)$-bit small-base modular multiplication rather than the fast multiplication \eqref{eq:mul-cost}. Unlike the strict tape-head model of Definition~\ref{def:mtm}, the C++ segmented sieve indexes packed words directly and charges an instrumented $64$-bit operation count based on limb operations, sieve marks, and word scans. It also tracks a logical footprint of modeled visited work-array bits, defined as the sum of high-water marks across the work arrays.

All $4{,}096$ outputs satisfy $p(N, k) = k + t^* N$ with all $713{,}279$ earlier candidates verified composite or equal to $1$; independent GNU Multiple Precision (GMP) primality checks classify $175$ outputs as definite primes and the remaining $3{,}921$ as probable primes. Single-run elapsed times are measured under \texttt{-O2 -march=native} using \texttt{mulx}/\texttt{adcx}/\texttt{adox} limb kernels on a $16$-core AMD Ryzen~9~9950X3D processor with two parallel batches of $16$ runs per modulus.

\begin{figure}[!htb]
\centering
\includegraphics[width=\linewidth]{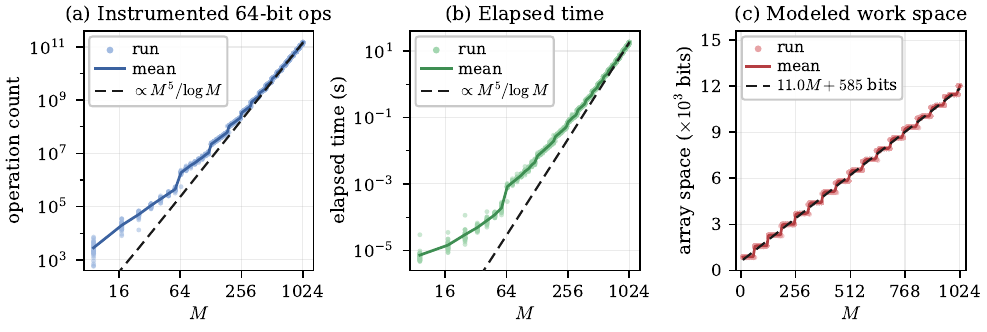}
\caption{Empirical scaling of Algorithm~\ref{alg:grh-ap} (fixed-point upper bound for $2 (\log n)^2$ capped at $n - 1$, $64$-bit schoolbook code, $32$ runs per modulus): (a)~instrumented $64$-bit operations and (b)~per-run elapsed time (s) under $16$-way execution on log--log axes with a $\propto M^5 / \log M$ curve anchored at $M = 1025$, and (c)~modeled visited work-array bits ($10^3$ bits) with a linear fit to sample means ($M \Ge 65$). Dots show individual runs and solid curves show means.}
\label{fig:grh-scaling}
\end{figure}

Theorem~\ref{thm:grh-ap} bounds the worst case over all coprime pairs $(N, k)$, whereas these experiments sample random residues $k \in (\Z / N \Z)^\times$ and employ schoolbook multiplication. Under the prime-density heuristic that odd progressions modulo $N = 2^m$ have local density $2 / \log p(N, k)$, the typical stopping index satisfies $t^* = \Theta(M)$ rather than the worst-case GRH ceiling $O(N M^2)$ in \eqref{eq:grh-t-bound}. Among the $713{,}279$ earlier candidates across all $4{,}096$ runs, $1$ candidate equals $1$ and the preliminary divisibility guards $2 \nmid n$ and $3 \nmid n$ discard $238{,}419$, or $33.4\%$. All $474{,}859$ remaining composites fail the single base-$2$ probable-prime filter. To form a reference model for typical schoolbook runs, suppose that $t^* = O(M)$, that $p(N, k)$ and the odd part $u$ in $p(N, k) - 1 = 2^\nu u$ have $\Theta(M)$ bits, and that every earlier composite reaching the base-$2$ test fails there, as occurred throughout the sweep. The scan then performs $O(M)$ earlier base-$2$ tests at cost $O(M^3)$ each for a total of $O(M^4)$, while each of the $\Theta(M^2 / \log M)$ tested prime bases on $p(N, k)$ requires $\Theta(M)$ modular squarings at schoolbook cost $\Theta(M^2)$ each. Under these assumptions, final certification dominates the operation count while modeled visited space remains $O(M)$ bits, yielding the reference scaling
\begin{equation}
\label{eq:grh-schoolbook}
  \Theta\biggl(\frac{M^3}{\log M} \cdot M^2\biggr) = \Theta\biggl(\frac{M^5}{\log M}\biggr).
\end{equation}

\begin{table}[!htb]
\centering
\small
\setlength{\tabcolsep}{5.2pt}
\renewcommand{\arraystretch}{1.12}
\begin{tabular}{@{}rrrrrrr@{}}
\toprule
$\boldsymbol{\log_2 N}$ & $\boldsymbol{M}$ & \textbf{Mean} $\boldsymbol{t^*}$ & \textbf{Mean} $\boldsymbol{\pi(H_{\mathrm{final}})}$ & \textbf{Mean ops} & \textbf{Max visited bits} & \textbf{Mean time (ms)} \\
\midrule
$8$ & $9$ & $1.6$ & $18.8$ & $2.837 \times 10^{3\phantom{0}}$ & $896$ & $0.007$ \\
$16$ & $17$ & $6.9$ & $64.5$ & $1.980 \times 10^{4\phantom{0}}$ & $896$ & $0.014$ \\
$32$ & $33$ & $9.2$ & $192.0$ & $1.102 \times 10^{5\phantom{0}}$ & $896$ & $0.049$ \\
$64$ & $65$ & $19.4$ & $597.4$ & $1.890 \times 10^{6\phantom{0}}$ & $1{,}600$ & $0.829$ \\
$128$ & $129$ & $35.9$ & $1{,}939.2$ & $2.233 \times 10^{7\phantom{0}}$ & $2{,}304$ & $6.997$ \\
$256$ & $257$ & $61.4$ & $6{,}559.5$ & $3.410 \times 10^{8\phantom{0}}$ & $3{,}712$ & $72.923$ \\
$512$ & $513$ & $153.1$ & $22{,}712.6$ & $6.542 \times 10^{9\phantom{0}}$ & $6{,}400$ & $1{,}008.476$ \\
$768$ & $769$ & $238.1$ & $47{,}384.9$ & $3.995 \times 10^{10}$ & $9{,}216$ & $5{,}260.856$ \\
$1024$ & $1025$ & $319.5$ & $80{,}189.9$ & $1.487 \times 10^{11}$ & $12{,}032$ & $18{,}145.375$ \\
\bottomrule
\end{tabular}
\caption{Representative dyadic moduli ($32$ random odd residues each; fixed-point upper bound for $2 (\log n)^2$ capped at $n - 1$, with $H_{\mathrm{final}}$ at the returned prime; $64$-bit schoolbook code; $16$-way per-run timings).}
\label{tab:grh-num}
\end{table}

Figure~\ref{fig:grh-scaling} displays all $4{,}096$ runs together with sample means and anchored reference curves, and Table~\ref{tab:grh-num} records summary statistics at nine representative moduli.

From $M = 257$ to $M = 1025$, mean instrumented operations grow by a factor of $435.9\times$, from $3.410 \times 10^8$ to $1.487 \times 10^{11}$, and mean single-run elapsed time grows by $248.8\times$, from $72.923\text{ ms}$ to $18.145\text{ s}$, compared with an $807.8\times$ increase in the anchored $M^5 / \log M$ reference curve \eqref{eq:grh-schoolbook}. These finite-range measurements illustrate the practical cost of the schoolbook implementation rather than identifying an asymptotic exponent or validating the worst-case MTM bound. Mean stopping indices grow roughly linearly in $M$, reaching $319.5$ at $N = 2^{1024}$. Individual modeled visited work-array bits step in $64$-bit word increments, and their $32$-run means follow the linear fit $11.0 M + 585$ bits over $M \Ge 65$, peaking at $12{,}032$ bits, or $1.47\text{ KiB}$, at $N = 2^{1024}$.

\section{Linear-edge tensor networks and quadrature}
\label{sec:engine}

This section builds the four-stage pipeline used in Sections~\ref{sec:btn-ap} and~\ref{sec:counting}. Arithmetic gadgets (Lemmas~\ref{lem:basic-gadgets}--\ref{lem:power-gadget}) encode witnesses in linear edge count, dyadic-boxed Laplace--Cauchy quadrature (Lemma~\ref{lem:quad-decomp}) expands the analytic weight into bitwise products, a CRT block-grouped matrix chain (Lemma~\ref{lem:matrix-chain}) reduces them to linear-precision contractions, and Lemma~\ref{lem:rounding} recovers the value by exact rounding.

\subsection{Boolean tensor networks and elementary gadgets}
\label{subsec:btn}

\begin{definition}
\label{def:btn}
Let $R := \Z / 2^P \Z$ with $P \in \Z_{\Ge 1}$. A bipartite Boolean tensor network (BTN) $\mathcal{N} = (G, \{T_v\}_{v \in V})$ over $R$ consists of a nonempty finite bipartite multigraph $G = (V_L \sqcup V_R, E)$ without self-loops, equipped with a fixed ordering $\delta(v)$ of the edges incident to each $v \in V := V_L \sqcup V_R$, edge set $E(\mathcal{N}) := E(G)$, maximum degree $\Delta(\mathcal{N}) := \Delta(G) := \max_{v \in V} \deg(v)$, and a local tensor $T_v : \{0, 1\}^{\deg(v)} \to R$ at each vertex $v \in V$. Its contraction value is
\begin{equation}
\label{eq:btn-contraction}
  Z(\mathcal{N}) := \sum_{x \in \{0, 1\}^E} \prod_{v \in V} T_v\bigl(x|_{\delta(v)}\bigr) \in R,
\end{equation}
where $x|_{\delta(v)}$ is the restriction of $x$ to the ordered tuple $\delta(v)$.

A BTN gadget with open boundary wires $E_{\mathrm{bd}} \subseteq E$ models each boundary wire as a dangling half-edge, equivalently terminated by a placeholder degree-$1$ all-ones vertex, and counts boundary wires in $|E|$. It represents the function of a fixed boundary assignment $x|_{E_{\mathrm{bd}}}$ obtained by summing the product over all internal assignments $x|_{E \setminus E_{\mathrm{bd}}}$, where inadmissible boundary assignments have zero satisfying extensions. Gluing two gadgets along matching boundary wires identifies each matched pair into one internal edge, inserting a degree-$2$ equality vertex when both endpoints lie in the same bipartition part.

A family of BTNs parametrized by an integer $s \Ge 1$ and an instance description of bit-length $\poly(s)$ is uniformly polynomial-time evaluable if a deterministic MTM computes $P$ and the ordered adjacency lists of $G$ from the instance description in $\poly(s)$ bit time and space, and a deterministic MTM computes $T_v(y)$ from the instance description, $v \in V$, and $y \in \{0, 1\}^{\deg(v)}$ in $\poly(s)$ bit time and space.
\end{definition}

\needspace{5\baselineskip}
Our subexponential $N^{o(1)}$ algorithms invoke as a standalone deterministic module the scalar $\ell = 1$ specialization of the constructive linear-precision contraction algorithm of \citet[Appendix~D, Theorem~D.1]{openai2026eth}, whose Lean~4 development verifies exact bounded-width CNF counting at a weaker exponent. We state its input--output specification as Oracle~\ref{ora:btn} so that the reductions in Sections~\ref{sec:engine}--\ref{sec:counting} and the Lean~4 development depend only on this interface.

\begin{oracle}[BTN]
\label{ora:btn}
For any fixed constant $C > 0$ and any uniformly polynomial-time evaluable family of bipartite BTNs $\mathcal{N} = (G, \{T_v\})$ over $R = \Z / 2^P \Z$ with $P \in \Z_{\Ge 1}$, parametrized by $s \Ge 2$ and obeying
\begin{equation}
\label{eq:btn-cond}
  |E(G)| \Le C s, \qquad \Delta(G) \Le \lceil s^{9/10} \rceil, \qquad 1 \Le P \Le C s,
\end{equation}
a deterministic MTM computes $Z(\mathcal{N}) \in R$ in \eqref{eq:btn-contraction} in bit time $2^{O(s / \sqrt{\log s})}$ and working space $\poly(s)$ bits, with implied constants depending only on $C$ and the family's polynomial evaluation bounds.
\end{oracle}

\needspace{5\baselineskip}
To encode arithmetic constraints inside BTNs while keeping linear edge counts and unit multiplicities, we collect four elementary linear-edge gadgets.

\begin{lemma}
\label{lem:basic-gadgets}
Let $M \Ge 2$ and $R = \Z / 2^P \Z$. On $M$-bit unsigned integers encoded in binary on $M$ edges, each of the following constraints is realized by a uniformly polynomial-time evaluable bipartite BTN over $R$ whose local tensors take values in $\{0, 1\}$ and whose internal edges are uniquely determined with multiplicity $1$ by each admissible boundary assignment:
\begin{enumerate}[(a)]
  \item Bipartite edge subdivision at most doubles $|E|$, and fanout replication into $c = O(1)$ copies uses $O(c M)$ edges and maximum degree $c + 1$.
  \item Overflow-free addition $x + y = z$, carry addition $x + y = z + 2^M \gamma$ with $\gamma \in \{0, 1\}$, and constant clamping $x = a$ for $a \in [0, 2^M - 1]$ each use $O(M)$ edges and maximum degree $O(1)$.
  \item Strict inequality $x < y$ and range membership $A \Le x \Le B$ for fixed $A, B \in [0, 2^M - 1]$ each use $O(M)$ edges and maximum degree $O(1)$.
  \item For any fixed $b \in \Z$, the relation $y = x + b$ with $y \in [0, 2^M - 1]$ uses $O(M)$ edges and maximum degree $O(1)$, realized by a constant-$0$ tensor when $|b| \Ge 2^M$.
\end{enumerate}
\end{lemma}

\begin{proof}[Proof of Lemma~\ref{lem:basic-gadgets}]
(a)~Subdividing a same-part edge inserts a degree-$2$ equality vertex $\ind_{x_1 = x_2}$ on bits $x_1, x_2 \in \{0, 1\}$ in the opposite part, and fanout places a degree-$(c + 1)$ equality vertex per bit.

(b)~For $0 \Le j < M$, let $x_j, y_j, z_j \in \{0, 1\}$ denote the $j$-th binary digits of $x, y, z$, respectively, with $j = 0$ least significant. Addition uses a ripple-carry chain of $M$ degree-$5$ full-adder vertices with carry bits $\gamma_j \in \{0, 1\}$ for $0 \Le j \Le M$, enforcing $x_j + y_j + \gamma_j = z_j + 2 \gamma_{j + 1}$ with $\gamma_0 = 0$; setting $\gamma_M = 0$ forbids overflow, while exposing $\gamma = \gamma_M$ yields carry addition. In both cases the carries are fixed inductively from $\gamma_0 = 0$, and constant clamping uses $M$ degree-$1$ vertices.

(c)~Strict inequality $x < y$ is enforced by a most- to least-significant-bit (MSB-to-LSB) finite-automaton chain of $M$ degree-$6$ vertices carrying two comparison state bits $(e_j, \ell_j) \in \{0, 1\}^2$, representing prefix equality and confirmed strict order. Starting from $(e_M, \ell_M) = (1, 0)$, vertex $j$ updates, with $\vee$ denoting logical OR,
\begin{equation*}
  e_j = e_{j + 1} \ind_{x_j = y_j}, \qquad
  \ell_j = \ell_{j + 1} \vee \bigl(e_{j + 1} \ind_{x_j < y_j}\bigr),
\end{equation*}
rejects whenever $e_{j + 1} = 1$ and $x_j > y_j$, and accepts terminal state $(e_0, \ell_0) = (0, 1)$. Non-strict inequality $x \Le y$ uses the same automaton accepting both $(1, 0)$ and $(0, 1)$, and fanning out $x$ into two copies combines $A \Le x$ with $x \Le B$ to enforce $A \Le x \Le B$.

(d)~For $y = x + b$, when $|b| \Ge 2^M$ we place a degree-$1$ constant-$0$ vertex on one boundary bit and degree-$1$ constant-$1$ vertices on the remaining $2 M - 1$ boundary bits. When $|b| < 2^M$, the relation reduces to $x + b = y$ for $b \Ge 0$ and to $y + (-b) = x$ for $b < 0$ via addition, constant clamping, and same-part edge subdivision.
\end{proof}

\needspace{5\baselineskip}
To express the M\"obius function $\mu(d)$ inside a BTN without factoring $d$, we record the unique bounded B\'ezout representation of coprime residues modulo $d$.

\begin{lemma}
\label{lem:bezout}
For every integer $d \Ge 2$ and every $1 \Le h < d$, one has $\gcd(h, d) = 1$ if and only if there exists a unique integer pair $(u, v)$ satisfying
\begin{equation}
\label{eq:bezout-bounds}
  1 \Le u \Le d - 1, \qquad 0 \Le v \Le h - 1, \qquad u h = v d + 1.
\end{equation}
Consequently, the M\"obius function satisfies the exact witness-indexed identity
\begin{equation}
\label{eq:ramanujan-mu}
  \mu(d) = \sum_{\substack{1 \Le h < d \\ \gcd(h, d) = 1}} e^{2 \pi i h / d}
  = \sum_{\substack{1 \Le h < d,\; 1 \Le u < d,\; 0 \Le v < h \\ u h = v d + 1}} e^{2 \pi i h / d}.
\end{equation}
\end{lemma}

\begin{proof}[Proof of Lemma~\ref{lem:bezout}]
If $(u, v)$ satisfies \eqref{eq:bezout-bounds}, then $\gcd(h, d) \mid 1$. Conversely, if $\gcd(h, d) = 1$, there is a unique inverse $u \in \{1, \dotsc, d - 1\}$ with $u h \equiv 1 \pmod d$, which uniquely fixes $v := (u h - 1) / d$; since $1 \Le u h \Le (d - 1) h$, we have $0 \Le v \Le h - 1$. The first equality in \eqref{eq:ramanujan-mu} is the standard Ramanujan sum modulo $d$ \citep{montgomery2007multiplicative}, and the second follows from the bijection between coprime $h$ and tuples $(h, u, v)$ obeying \eqref{eq:bezout-bounds}.
\end{proof}

\needspace{4\baselineskip}
\subsection{Linear-edge FFT integer multiplication and powering gadgets}
\label{subsec:fft}

To multiply $M$-bit integers inside a BTN using $O(M)$ edges and $O(\sqrt{M \log M})$ degree, building on \citet{akshima2026ecdl}, we first locate an FFT prime modulus unconditionally using \citet{xylouris2018linnik}.

\begin{lemma}
\label{lem:fft-prime}
Let $M \Ge 16$, and set the word width, block count, and transform length by
\begin{equation}
\label{eq:fft-params}
  b := \lceil \log_2 M \rceil, \qquad
  K_0 := \lceil M / b \rceil, \qquad
  D := 2^{\lceil \log_2(2 K_0) \rceil}.
\end{equation}
Then a deterministic MTM computes in $\poly(M)$ bit time and space the least prime $p$ congruent to $1$ modulo the smallest power of two exceeding $K_0 2^{2 b}$, a primitive $D$-th root of unity $\rho \in \F_p^\times$, and $D^{-1} \bmod p$, satisfying
\begin{equation*}
  p > K_0 2^{2 b}, \qquad
  D \mid (p - 1), \qquad
  p = O(M^{15}).
\end{equation*}
\end{lemma}

\begin{proof}[Proof of Lemma~\ref{lem:fft-prime}]
Set the dyadic step $Q := 2^{\lceil \log_2(K_0 2^{2 b} + 1) \rceil}$, which is the smallest power of two exceeding $K_0 2^{2 b}$. For $M \Ge 16$, $b \Ge 4$ and $2 K_0 \Le K_0 2^{2 b}$, while $D$ in \eqref{eq:fft-params} and $Q$ are powers of $2$ with $D \Le Q$, so $D \mid Q$ and $Q > K_0 2^{2 b}$. By \citet{xylouris2018linnik}, the least prime $p = c Q + 1$ ($c \Ge 1$) satisfies
\begin{equation*}
  Q = O\biggl(\frac{M^3}{\log M}\biggr), \qquad
  p \Le C_0 Q^{5} = O(M^{15}),
\end{equation*}
for an absolute constant $C_0 \Ge 1$, and obeys $p > Q > K_0 2^{2 b}$ and $D \mid Q \mid (p - 1)$. Testing $c Q + 1$ for $c = 1, 2, \dotsc$ by trial division up to $\sqrt{c Q + 1} = O(M^{7.5})$ locates $p$ deterministically in $\poly(M)$ bit time and space.

To construct $\rho$, search $g = 2, 3, \dotsc, p - 1$ for the least residue satisfying \mbox{$g^{(p - 1) / 2} \equiv -1 \pmod p$}, which exists because $(p - 1) / 2$ elements of $\F_p^\times$ are quadratic non-residues, and set \mbox{$\rho := g^{(p - 1) / D} \bmod p$}. Since $p$ is odd and $D$ is a power of $2$, $\rho$ has exact order $D$ because
\begin{equation*}
  \rho^{D / 2} \equiv g^{(p - 1) / 2} \equiv -1 \not\equiv 1 \pmod p, \qquad
  \rho^D \equiv g^{p - 1} \equiv 1 \pmod p.
\end{equation*}
Finally, the extended Euclidean algorithm finds $D^{-1} \bmod p$ in $\poly(\log M)$ time.
\end{proof}

Using $p$ and $\rho$ from Lemma~\ref{lem:fft-prime}, a two-stage number-theoretic transform over $\F_p$ realizes $M$-bit multiplication in linear edge count and $O(\sqrt{M \log M})$ degree; see Figure~\ref{fig:fft-quad}(a) (p.~\pageref{fig:fft-quad}).

\begin{lemma}
\label{lem:fft-mul}
For $M \Ge 16$, there is a uniformly polynomial-time evaluable bipartite BTN $G_{\mathrm{mul}}(M)$ over $R = \Z / 2^P \Z$ with $\{0, 1\}$-valued local tensors and boundary wires encoding $0 \Le x, y < 2^M$ and $0 \Le z < 2^{2 M}$ whose contraction over internal edges equals $\ind_{x \cdot y = z}$ with unit multiplicity, using $|E(G_{\mathrm{mul}}(M))| = O(M)$ edges and degree $\Delta(G_{\mathrm{mul}}(M)) = O(\sqrt{M \log M})$. For $1 \Le M < 16$, one degree-$4 M$ vertex suffices in $O(1)$ edges.
\end{lemma}

\begin{proof}[Proof of Lemma~\ref{lem:fft-mul}]
Take $b, K_0, D$ from \eqref{eq:fft-params} and $p, \rho$ from Lemma~\ref{lem:fft-prime}, and set the radices and wire width by
\begin{equation*}
  R_1 := 2^{\lfloor (\log_2 D) / 2 \rfloor}, \qquad
  R_2 := D / R_1, \qquad
  w := \lceil \log_2 p \rceil = O(\log M).
\end{equation*}
Expand $x, y$ in base $2^b$ into $K_0$ words $x_j, y_j \in [0, 2^b - 1]$, clamping the top $K_0 b - M$ input bits to $0$, and expand $z$ into $2 K_0$ words $z_j \in [0, 2^b - 1]$, clamping the top $2 K_0 b - 2 M$ output bits to $0$. Pad $x_j = y_j = 0$ for $K_0 \Le j < D$, and constrain every intermediate $\F_p$-wire to $w$ bits representing $[0, p - 1]$.

Writing $j = j_1 R_2 + j_2$ and $k = k_2 R_1 + k_1$ with $0 \Le j_1, k_1 < R_1$ and $0 \Le j_2, k_2 < R_2$, and using $\rho^{R_1 R_2} = \rho^D = 1$, the $D$-point Cooley--Tukey discrete Fourier transform (DFT) factors as
\begin{equation*}
  \sum_{j = 0}^{D - 1} x_j \rho^{j k}
  = \sum_{j_2 = 0}^{R_2 - 1} \biggl( \rho^{k_1 j_2} \sum_{j_1 = 0}^{R_1 - 1} x_{j_1 R_2 + j_2} \bigl(\rho^{R_2}\bigr)^{j_1 k_1} \biggr) \bigl(\rho^{R_1}\bigr)^{j_2 k_2}.
\end{equation*}
Accordingly, the forward transform and multiplication layers of $G_{\mathrm{mul}}(M)$ begin with $R_2$ vertices each for $x$ and $y$ enforcing the $R_1$-point inner DFT with root $\rho^{R_2}$. The next layer multiplies each intermediate word by the twiddle factor $\rho^{k_1 j_2} \bmod p$, followed by $R_1$ vertices each for $x$ and $y$ enforcing the $R_2$-point outer DFT with root $\rho^{R_1}$. A pointwise layer then enforces the $D$ products modulo $p$ via degree-$3 w$ vertices.

For the inverse transform and carry layers, apply the two-stage inverse DFT with root $\rho^{-1}$ and scaling $D^{-1} \bmod p$ to produce canonical words $c_0, \dotsc, c_{D - 1} \in [0, p - 1]$, terminating the wires $c_j$ for $2 K_0 \Le j < D$ with degree-$1$ vertices clamping $c_j = 0$. Introduce carry wires $\gamma_0, \dotsc, \gamma_{2 K_0}$ of width $b + \lceil \log_2 K_0 \rceil$ bits with $\gamma_0 = \gamma_{2 K_0} = 0$, and at each $0 \Le j < 2 K_0$ place a vertex enforcing
\begin{equation*}
  c_j + \gamma_j = z_j + 2^b \gamma_{j + 1}, \qquad 0 \Le z_j < 2^b, \qquad 0 \Le \gamma_{j + 1} < K_0 2^b.
\end{equation*}
Because the base-$2^b$ digit polynomials of $x$ and $y$ have degree at most $K_0 - 1$ and $D \Ge 2 K_0$, cyclic convolution coincides with ordinary convolution and $c_{2 K_0 - 1} = 0$, enforced inside carry vertex $j = 2 K_0 - 1$ so every edge has two endpoints; subdividing same-part edges via Lemma~\ref{lem:basic-gadgets} ensures bipartiteness.

Extending $x_u = y_v = 0$ outside $0 \Le u, v < K_0$, each exact convolution coefficient satisfies
\begin{equation}
\label{eq:conv-bound}
  0 \Le \sum_{u + v = j} x_u y_v \Le K_0 (2^b - 1)^2 < K_0 2^{2 b} < p,
\end{equation}
so the canonical words $c_j \in [0, p - 1]$ recover these exact convolution coefficients without modular wrap-around, and $c_j = 0$ for $j \Ge 2 K_0 - 1$. Inductively, if $\gamma_j < K_0 2^b$, then \eqref{eq:conv-bound} gives
\begin{equation*}
  c_j + \gamma_j < K_0 (2^b - 1)^2 + K_0 2^b \Le K_0 2^{2 b},
\end{equation*}
so $\gamma_{j + 1} = \lfloor (c_j + \gamma_j) / 2^b \rfloor < K_0 2^b$. Summing $(c_j + \gamma_j) 2^{b j} = (z_j + 2^b \gamma_{j + 1}) 2^{b j}$ with $\gamma_0 = 0$ gives
\begin{equation*}
  x \cdot y = \sum_{j = 0}^{2 K_0 - 1} c_j 2^{b j} = \sum_{j = 0}^{2 K_0 - 1} z_j 2^{b j} + 2^{2 K_0 b} \gamma_{2 K_0},
\end{equation*}
where the two terms obey the range bounds
\begin{equation*}
  0 \Le x \cdot y < 2^{2 M} \Le 2^{2 K_0 b}, \qquad
  0 \Le \sum_{j = 0}^{2 K_0 - 1} z_j 2^{b j} < 2^{2 K_0 b}.
\end{equation*}
Hence $\gamma_{2 K_0} = 0$ holds uniquely for $z = x \cdot y$, with the top $2 K_0 b - 2 M$ bits of $z$ zero.

Because the inputs $(x, y)$ uniquely determine all intermediate wires in canonical form, all internal wires have unit multiplicity. Each local DFT vertex entry is evaluated in $O((R_1^2 + R_2^2) \MZ(w)) = \poly(M)$ bit time by checking its defining linear relations in $\F_p$, so $G_{\mathrm{mul}}(M)$ is uniformly polynomial-time evaluable. Finally, by \eqref{eq:fft-params} and Lemma~\ref{lem:fft-prime} we have $D = \Theta(M / \log M)$, $w = O(\log M)$, and $R_1, R_2 = \Theta(\sqrt{M / \log M})$, giving
\begin{equation*}
  \bigl|E(G_{\mathrm{mul}}(M))\bigr| = O\bigl(D w + K_0 (b + \log K_0)\bigr) = O(M), \qquad
  \Delta\bigl(G_{\mathrm{mul}}(M)\bigr) = O\bigl((R_1 + R_2) w\bigr) = O(\sqrt{M \log M}),
\end{equation*}
which establishes the claimed edge-count and maximum-degree bounds.
\end{proof}

Chaining binary-exponentiation copies of Lemma~\ref{lem:fft-mul} yields exact and modular powering gadgets; for bounded powers $y^j = z < 2^M$, tight prefix widths keep the edge count independent of $j$.

\needspace{7\baselineskip}
\begin{lemma}
\label{lem:power-gadget}
Let $M \Ge 2$ be an integer. Both powering constraints below are realized by uniformly polynomial-time evaluable bipartite BTNs over $R = \Z / 2^P \Z$ with $\{0, 1\}$-valued local tensors, unit multiplicity, and maximum degree $O(\sqrt{M \log M})$:
\begin{enumerate}[(a)]
  \item For any $1 \Le j \Le M$, enforcing exact powering $y^j = z$ on $M$-bit unsigned integers $y, z \in [0, 2^M - 1]$ uses $O(M)$ edges (independent of $j$).
  \item For any $j \Ge 1$, modulus $N \in [2, 2^M - 1]$, and residue $k \in [0, N - 1]$, enforcing modular powering $n^j \equiv k \pmod N$ on $n \in [0, 2^M - 1]$ runs in uniform construction time $\poly(M + \log(j + 1))$ and uses $O\bigl(M (1 + \log j)\bigr)$ edges.
\end{enumerate}
\end{lemma}

\begin{proof}[Proof of Lemma~\ref{lem:power-gadget}]
Write $j$ in binary from most significant to least significant bit with digits $j_i \in \{0, 1\}$ as
\begin{equation*}
  j = \sum_{i = 0}^{t - 1} j_i 2^{t - 1 - i}, \qquad j_0 = 1, \qquad t := \lfloor \log_2 j \rfloor + 1 = O(1 + \log j),
\end{equation*}
and define the binary exponent prefixes $e_0 := 1$ and $e_i := 2 e_{i - 1} + j_i$ for $1 \Le i \Le t - 1$, so $e_{t - 1} = j$.

(a)~For exact powering $y^j = z$ with $1 \Le j \Le M$, if $j = 1$ we simply identify $y = z$ via $M$ equality edges. Assume now $2 \Le j \Le M$, and set the prefix bit-widths
\begin{equation*}
  B := \lfloor M / j \rfloor + 1 \Le M, \qquad
  W_i := B e_i \quad (0 \Le i \Le t - 1), \qquad
  \sum_{i = 0}^{t - 1} W_i = B \sum_{i = 0}^{t - 1} e_i \Le 2 B j \Le 2 (M + j) \Le 4 M,
\end{equation*}
using $e_i \Le \lfloor j / 2^{t - 1 - i} \rfloor$ to bound $\sum_{i = 0}^{t - 1} e_i \Le 2 j$. Any $y \in [0, 2^M - 1]$ with $y^j < 2^M$ satisfies $y < 2^{M / j} < 2^B$, so clamping the upper $M - B$ bits of $y$ to $0$ via Lemma~\ref{lem:basic-gadgets} restricts $y$ to a $B$-bit word without excluding any solution. Fan out these $B$ bits via a binary tree of degree-$3$ vertices from Lemma~\ref{lem:basic-gadgets} to supply $y$ to the initial power wire $v_0 = y$ and each step $i \Ge 1$ with $j_i = 1$, using $O(B t) = O\bigl((M / j) \log(j + 1)\bigr) = O(M)$ edges.

Maintain intermediate power wires $v_i = y^{e_i}$ of bit-width $W_i$, starting with $v_0 = y$; because $y < 2^B$, every intermediate power obeys $y^{e_i} < 2^{B e_i} = 2^{W_i}$ with no overflow. At each step $1 \Le i \Le t - 1$, duplicate $v_{i - 1}$ into two copies via $W_{i - 1}$ degree-$3$ fanout vertices from Lemma~\ref{lem:basic-gadgets} and square $v_{i - 1}$ into a $2 W_{i - 1}$-bit wire $s_i = v_{i - 1}^2$ via Lemma~\ref{lem:fft-mul}. If $j_i = 0$, identify $v_i = s_i$; if $j_i = 1$, zero-pad $y$ from $B$ to $2 W_{i - 1}$ bits, where $2 W_{i - 1} \Ge 2 B > B$, and multiply $s_i \cdot y$ into a $W_i$-bit wire $v_i$ via Lemma~\ref{lem:fft-mul} with the upper $4 W_{i - 1} - W_i$ bits clamped to $0$. Finally, since $W_{t - 1} = B j > M$, wire the lowest $M$ bits of $v_{t - 1} = y^j$ to $z$ and clamp the upper $B j - M$ bits of $v_{t - 1}$ to $0$, rejecting precisely those bases with $y^j \Ge 2^M$. Applying Lemma~\ref{lem:fft-mul} at widths $W_i \Le 2 M$ gives edge count $O\bigl(\sum_i W_i + M\bigr) = O(M)$, degree $O(\sqrt{M \log M})$, and unit multiplicity for all internal wires.

(b)~For modular powering, first enforce the initial Euclidean reduction $n = q_0 N + u$ with $0 \Le u < N$ and $0 \Le q_0 = \lfloor n / N \rfloor < 2^M$ via Lemma~\ref{lem:fft-mul}, $2 M$-bit overflow-free addition, and the strict comparator $u < N$ from Lemma~\ref{lem:basic-gadgets}, zero-padding $n$ and $u$ to $2 M$ bits. Fan out the $M$ bits of $u$ through a binary tree of degree-$3$ vertices from Lemma~\ref{lem:basic-gadgets} to supply one copy of $u$ to the initial accumulator and to each step $i \Ge 1$ with $j_i = 1$. Then perform binary exponentiation modulo $N$ using at most $2 t$ modular multiplication steps $a b = q N + u'$ on operands $a, b \in [0, N - 1]$ with quotient $q \in [0, N - 1]$ and remainder $u' \in [0, N - 1]$, duplicating the accumulator via $M$ degree-$3$ fanout vertices at each squaring step and clamping the final accumulator to $k$. Each step attaches $2 M$-bit overflow-free addition with $u'$ zero-padded to $2 M$ bits together with the strict comparator $u' < N$ from Lemma~\ref{lem:basic-gadgets}; since $0 \Le a b < N^2 < 2^{2 M}$, the comparator forces $0 \Le q = \lfloor a b / N \rfloor < N$ and fixes $(q, u')$ uniquely by Euclidean division. Every internal wire has multiplicity $1$, the network is built in $\poly(M + \log(j + 1))$ time from the binary expansion of $j$, and the $O(1 + \log j)$ copies of $G_{\mathrm{mul}}(M)$ and comparators total $O\bigl(M (1 + \log j)\bigr)$ edges and maximum degree $O(\sqrt{M \log M})$.
\end{proof}

\subsection{Dyadic-boxed rotated Laplace--Cauchy quadrature and matrix chains}
\label{subsec:quadrature}

Extending the single-variable Cauchy-kernel framework of \citet{ni2026prime} to Ramanujan-sum weights inside BTNs, we partition the domain into dyadic boxes and isolate the single-coordinate factor.

\needspace{7\baselineskip}
\begin{definition}
\label{def:quad-weight}
Fix $M \Ge 16$ and an integer triple $\ell = (\ell_d, \ell_m, \ell_y) \in \Z^3$ with $1 \Le \ell_d, \ell_m < M$ and $2 \Le \ell_y < M$. The associated dyadic box consists of all integer tuples $(d, h, m, y)$ satisfying
\begin{equation}
\label{eq:dyadic-domain}
  2^{\ell_d} \Le d < 2^{\ell_d + 1}, \qquad 1 \Le h < d, \qquad
  2^{\ell_m} \Le m < 2^{\ell_m + 1}, \qquad 2^{\ell_y} \Le y < 2^{\ell_y + 1},
\end{equation}
where $\ell_y \Ge 2$ ensures $y \Ge 4$ and bounds $\log y$ away from $0$. On \eqref{eq:dyadic-domain}, define the single-coordinate weight
\begin{equation}
\label{eq:W-def}
  W(d, h, m, y) := e^{2 \pi i h / d} \frac{\log m}{\log y}.
\end{equation}
\end{definition}

\begin{figure}[!htb]
\centering
\includegraphics[width=\linewidth]{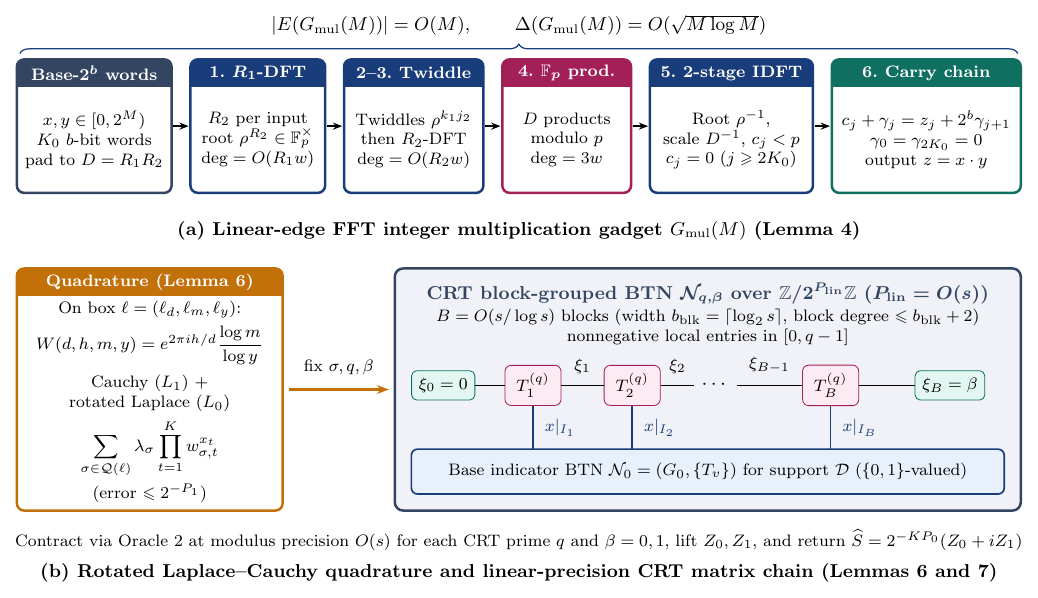}
\caption{Engine components of Section~\ref{sec:engine}: (a)~six-layer FFT multiplication gadget $G_{\mathrm{mul}}(M)$ (Lemmas~\ref{lem:fft-prime} and~\ref{lem:fft-mul}, and \eqref{eq:fft-params}--\eqref{eq:conv-bound}; IDFT denotes inverse DFT), and (b)~rotated Laplace--Cauchy quadrature of $W(d, h, m, y)$ (where $w_{\sigma, t}$ lists the bitwise factors of \eqref{eq:quad-approx} on edges $e_t$ with bits $x_t$) coupled to the CRT block-grouped matrix chain with block tensors $T_j^{(q)}$ in \eqref{eq:matrix-tensor} over $\Z / 2^{P_{\mathrm{lin}}} \Z$ in \eqref{eq:P-lin} (Lemmas~\ref{lem:quad-decomp} and~\ref{lem:matrix-chain}).}
\label{fig:fft-quad}
\end{figure}

In Lemma~\ref{lem:quad-decomp}, the accuracy parameter $P_1 \Ge 20 M$ can be chosen separately for each application, serving both the $r = 1$ search in Section~\ref{sec:btn-ap} and the $r$-form counting engine in Section~\ref{sec:counting}. Figure~\ref{fig:fft-quad}(b) (p.~\pageref{fig:fft-quad}) summarizes the pipeline connecting Lemmas~\ref{lem:quad-decomp} and~\ref{lem:matrix-chain}.

\begin{lemma}
\label{lem:quad-decomp}
Fix integers $M \Ge 16$ and $P_1 \Ge 20 M$, and a dyadic triple $\ell = (\ell_d, \ell_m, \ell_y)$ as in Definition~\ref{def:quad-weight}. For these fixed parameters $(M, P_1, \ell)$, there exist a deterministic set of quadrature tuples $\mathcal{Q}(\ell)$, computable in $\poly(M, P_1)$ bit time and space, and, for each $\sigma \in \mathcal{Q}(\ell)$, an explicit scalar $\lambda_\sigma \in \C$ and bitwise factors $\alpha_{\sigma, j}^{(d)}, \alpha_{\sigma, j}^{(h)}, \alpha_{\sigma, j}^{(m)}, \alpha_{\sigma, j}^{(y)} \in \C$ for $0 \Le j < M$ obeying, with absolute implied constants,
\begin{equation*}
  |\mathcal{Q}(\ell)| = O(M P_1^9), \qquad |\lambda_\sigma| = O(M).
\end{equation*}
Each $\lambda_\sigma$ and bitwise factor is deterministically approximable to additive error $2^{-P_2}$ in $\poly(M, P_1, P_2)$ bit time and space for any integer $P_2 \Ge 1$.

Writing $d_j, h_j, m_j, y_j \in \{0, 1\}$ for the binary digits of $(d, h, m, y)$ on the dyadic box \eqref{eq:dyadic-domain}, with the convention $z^0 := 1$ for any complex base $z$, these factors satisfy the uniform approximation
\begin{equation}
\label{eq:quad-approx}
  \biggl| W(d, h, m, y) - \sum_{\sigma \in \mathcal{Q}(\ell)} \lambda_\sigma \prod_{j = 0}^{M - 1} \bigl(\alpha_{\sigma, j}^{(d)}\bigr)^{d_j} \bigl(\alpha_{\sigma, j}^{(h)}\bigr)^{h_j} \bigl(\alpha_{\sigma, j}^{(m)}\bigr)^{m_j} \bigl(\alpha_{\sigma, j}^{(y)}\bigr)^{y_j} \biggr| \Le 2^{-P_1},
\end{equation}
and the partial-product bound
\begin{equation}
\label{eq:partial-prod}
  \prod_{j = 0}^{M - 1} \max\bigl(1, |\alpha_{\sigma, j}^{(d)}|\bigr)
  \max\bigl(1, |\alpha_{\sigma, j}^{(h)}|\bigr)
  \max\bigl(1, |\alpha_{\sigma, j}^{(m)}|\bigr)
  \max\bigl(1, |\alpha_{\sigma, j}^{(y)}|\bigr) \Le \exp(42 P_1) = 2^{O(P_1)}.
\end{equation}
\end{lemma}

\begin{proof}[Proof of Lemma~\ref{lem:quad-decomp}]
(a)~Define the normalized variables
\begin{equation*}
  \widetilde{d} := \frac{d}{2^{\ell_d}} \in [1, 2), \qquad
  \widetilde{h} := \frac{h}{2^{\ell_d}} \in (0, 2), \qquad
  \widetilde{m} := \frac{m}{2^{\ell_m}} \in [1, 2), \qquad
  \widetilde{y} := \frac{y}{2^{\ell_y}} \in [1, 2),
\end{equation*}
noting that $\widetilde{h} / \widetilde{d} = h / d \in (0, 1)$. Extending the single-variable Cauchy-kernel framework of \citet{ni2026prime}, we discretize the three analytic factors of \eqref{eq:W-def} via Cauchy's integral formula and the periodic trapezoidal rule \citep[Theorem~3.2]{trefethen2014exponential} using a common node count $L_1 := c_1 P_1$ for a sufficiently large fixed integer $c_1 \Ge 1$.

For $e^{2 \pi i h / d}$, take $|z_1 - 1/2| = 1$ with $z_1(\theta) = 1/2 + e^{i \theta}$. On $|\operatorname{Im} \theta| \Le \log(3/2)$, we have
\begin{equation*}
  |e^{i \theta}| \in \Bigl[\frac{2}{3}, \frac{3}{2}\Bigr], \qquad
  \bigl|z_1 - \widetilde{h} / \widetilde{d}\bigr| \Ge \frac{2}{3} - \frac{1}{2} = \frac{1}{6}, \qquad
  \bigl|e^{2 \pi i z_1}\bigr| \Le e^{3 \pi} = O(1),
\end{equation*}
so $e^{2 \pi i z_1} / (z_1 - \widetilde{h} / \widetilde{d})$ is analytic and bounded there, and $L_1$ nodes $\theta_{n_1} = 2 \pi n_1 / L_1$ for $0 \Le n_1 < L_1$ give
\begin{equation}
\label{eq:cauchy-exp}
  e^{2 \pi i h / d} = \frac{1}{L_1} \sum_{n_1 = 0}^{L_1 - 1} \frac{e^{2 \pi i z_1(\theta_{n_1})} e^{i \theta_{n_1}} \widetilde{d}}{z_1(\theta_{n_1}) \widetilde{d} - \widetilde{h}} + O(2^{-2 P_1}).
\end{equation}
Using $d_j = \bigl(1 - (-1)^{d_j}\bigr) / 2$ for $d_j \in \{0, 1\}$ expands $\widetilde{d}$ into $\ell_d + 2 \Le M + 1$ bitwise terms indexed by $k \in \{-1, 0, \dotsc, \ell_d\}$, where $k = -1$ denotes the constant term $1 - 2^{-\ell_d - 1}$:
\begin{equation}
\label{eq:d-tilde-expand}
  \widetilde{d} = \sum_{j = 0}^{\ell_d} 2^{j - \ell_d} d_j = \bigl(1 - 2^{-\ell_d - 1}\bigr) - \sum_{k = 0}^{\ell_d} 2^{k - \ell_d - 1} (-1)^{d_k}.
\end{equation}
For $0 \Le k \Le \ell_d$ in \eqref{eq:d-tilde-expand}, negating $\alpha_{\sigma, k}^{(d)}$ incorporates $(-1)^{d_k}$ while preserving $|\alpha_{\sigma, k}^{(d)}|$ without bit clamping, whereas $k = -1$ leaves all signs unchanged.

Here $\log z$ denotes the principal logarithm on the right half-plane $\operatorname{Re}(z) > 0$. For $\log m$, take $|z_2 - 3/2| = 1$ with $z_2(\phi) = 3/2 + e^{i \phi}$. On $|\operatorname{Im} \phi| \Le \log(5/4)$, we have
\begin{equation*}
  |e^{i \phi}| \in \Bigl[\frac{4}{5}, \frac{5}{4}\Bigr], \qquad
  |z_2 - \widetilde{m}| \Ge \frac{4}{5} - \frac{1}{2} = \frac{3}{10}, \qquad
  \operatorname{Re}(z_2) \Ge \frac{3}{2} - \frac{5}{4} = \frac{1}{4} > 0,
\end{equation*}
so $\log(2^{\ell_m} z_2) / (z_2 - \widetilde{m})$ is analytic of magnitude $O(M)$ and $L_1$ nodes $\phi_{n_2} = 2 \pi n_2 / L_1$ for $0 \Le n_2 < L_1$ give
\begin{equation}
\label{eq:cauchy-log}
  \log m = \frac{1}{L_1} \sum_{n_2 = 0}^{L_1 - 1} \frac{\bigl(\ell_m \log 2 + \log z_2(\phi_{n_2})\bigr) e^{i \phi_{n_2}}}{z_2(\phi_{n_2}) - \widetilde{m}} + O(M \cdot 2^{-2 P_1}).
\end{equation}
For $1 / \log y$ with $\ell_y \Ge 2$, take $|z_3 - 3/2| = 1$ with $z_3(\psi) = 3/2 + e^{i \psi}$. For fixed $\ell_y \Ge 2$, the pole of $1 / (\ell_y \log 2 + \log z_3)$ lies at $z_3 = 2^{-\ell_y}$, whose minimum distance from $3/2$ over $\ell_y \Ge 2$ is $5/4$, attained at $\ell_y = 2$. On $|\operatorname{Im} \psi| \Le \log(1.15) < \log(5/4)$, we have $|e^{i \psi}| \in [1/1.15, 1.15]$ and $|z_3 - \widetilde{y}| \Ge 3/10$, giving
\begin{equation*}
  \operatorname{Re}(z_3) \Ge \frac{3}{2} - 1.15 = 0.35, \qquad
  |2^{\ell_y} z_3| \Ge 4 \cdot 0.35 = 1.4, \qquad
  \operatorname{Re}\bigl(\log(2^{\ell_y} z_3)\bigr) \Ge \log(1.4) > 0.
\end{equation*}
Thus $L_1$ equispaced nodes $\psi_{n_3} = 2 \pi n_3 / L_1$ for $0 \Le n_3 < L_1$ on $z_3(\psi)$ give
\begin{equation}
\label{eq:cauchy-invlog}
  \frac{1}{\log y} = \frac{1}{L_1} \sum_{n_3 = 0}^{L_1 - 1} \frac{e^{i \psi_{n_3}}}{\bigl(\ell_y \log 2 + \log z_3(\psi_{n_3})\bigr) \bigl(z_3(\psi_{n_3}) - \widetilde{y}\bigr)} + O(2^{-2 P_1}).
\end{equation}

(b)~Next we represent each reciprocal by a rotated Laplace integral, rotating each denominator into the right half-plane so the integral converges uniformly. Set $v_1 := z_1(\theta_{n_1}) \widetilde{d} - \widetilde{h}$ and factor
\begin{equation*}
  e^{-i \theta_{n_1}} v_1 = \widetilde{d} \Bigl(1 + e^{-i \theta_{n_1}} \bigl(1/2 - \widetilde{h} / \widetilde{d}\bigr)\Bigr).
\end{equation*}
Because $\widetilde{d} \in [1, 2)$, $|1/2 - \widetilde{h} / \widetilde{d}| < 1/2$, and $|\arg(1 + \zeta)| \Le \arcsin(1/2) = \pi / 6$ for $|\zeta| \Le 1/2$, these give
\begin{equation*}
  \operatorname{Re}\bigl(e^{-i \theta_{n_1}} v_1\bigr) \Ge \frac{1}{2}, \qquad
  \bigl|e^{-i \theta_{n_1}} v_1\bigr| \Le 3, \qquad
  \bigl|\arg\bigl(e^{-i \theta_{n_1}} v_1\bigr)\bigr| \Le \frac{\pi}{6}.
\end{equation*}
Substituting $t = e^\tau$ and setting $f(\tau) := \exp\bigl(\tau - e^\tau e^{-i \theta_{n_1}} v_1\bigr)$ gives
\begin{equation*}
  v_1^{-1} = e^{-i \theta_{n_1}} \int_0^\infty \exp\bigl(-t e^{-i \theta_{n_1}} v_1\bigr) \,\D t
  = e^{-i \theta_{n_1}} \int_{-\infty}^{\infty} f(\tau) \,\D \tau.
\end{equation*}

On the strip $|\operatorname{Im} \tau| \Le \pi / 4$, the phase obeys
\begin{equation*}
  \bigl|\arg\bigl(e^\tau e^{-i \theta_{n_1}} v_1\bigr)\bigr| \Le \frac{\pi}{4} + \frac{\pi}{6} = \frac{5 \pi}{12} < \frac{\pi}{2},
\end{equation*}
so the integrand $f(\tau)$ is analytic with decay $O(e^{\operatorname{Re} \tau})$ as $\operatorname{Re} \tau \to -\infty$, $\exp\bigl(-\Omega(e^{\operatorname{Re} \tau})\bigr)$ as $\operatorname{Re} \tau \to +\infty$, $|f(\tau)| \Le e^\tau \exp(-e^\tau / 2)$ on $\R$, and uniform $L^1$ norm across every horizontal line $u + i b$ with $|b| \Le \pi / 4$:
\begin{equation*}
  \int_{-\infty}^{\infty} \bigl|f(u + i b)\bigr| \,\D u
  \Le \int_{-\infty}^{\infty} e^u \exp\biggl(-\frac{1}{2} \cos\biggl(\frac{5 \pi}{12}\biggr) e^u\biggr) \,\D u
  = \frac{2}{\cos(5 \pi / 12)} = O(1).
\end{equation*}
Set $L_0 := c_0 P_1^2$ for a sufficiently large fixed integer $c_0 \Ge 1$, with mesh step
\begin{equation}
\label{eq:laplace-step}
  \eta := \frac{3 P_1 + \log(6 P_1)}{L_0} = \Theta\biggl(\frac{1}{P_1}\biggr).
\end{equation}
On the infinite mesh $\tau_\nu := -3 P_1 + \nu \eta$ over $\nu \in \Z$, truncating to $\tau \in [-3 P_1, \log(6 P_1))$ leaves continuous and discrete tails bounded by
\begin{equation*}
  \int_{-\infty}^{-3 P_1} e^\tau \,\D \tau = e^{-3 P_1}, \qquad
  \int_{6 P_1}^{\infty} e^{-t / 2} \,\D t = 2 e^{-3 P_1}, \qquad
  \eta \sum_{\nu < 0 \text{ or } \nu \Ge L_0} |f(\tau_\nu)| = O(e^{-3 P_1}).
\end{equation*}
Retain the $L_0$ nodes $t_{\nu_1} = e^{\tau_{\nu_1}} \in (0, 6 P_1)$ for $0 \Le \nu_1 < L_0$; the omitted endpoint $\tau_{L_0} = \log(6 P_1)$ is included in the discrete tail above and contributes at most $6 P_1 \eta e^{-3 P_1} = O(e^{-3 P_1})$. The trapezoidal estimate on the translated mesh \citep[Theorem~5.1]{trefethen2014exponential} then gives
\begin{equation}
\label{eq:laplace-err}
  \biggl| v_1^{-1} - e^{-i \theta_{n_1}} \eta \sum_{\nu_1 = 0}^{L_0 - 1} f(\tau_{\nu_1}) \biggr|
  = O\bigl(e^{-\pi^2 / (2 \eta)} + e^{-3 P_1}\bigr)
  = O(2^{-2 P_1}).
\end{equation}

Expanding $\exp\bigl(-t_{\nu_1} e^{-i \theta_{n_1}} (z_1(\theta_{n_1}) \widetilde{d} - \widetilde{h})\bigr)$ bitwise gives, for $0 \Le j \Le \ell_d$,
\begin{equation*}
  \alpha_{\sigma, j}^{(d)} = \exp\bigl(-t_{\nu_1} e^{-i \theta_{n_1}} z_1(\theta_{n_1}) 2^{j - \ell_d}\bigr), \qquad
  \alpha_{\sigma, j}^{(h)} = \exp\bigl(t_{\nu_1} e^{-i \theta_{n_1}} 2^{j - \ell_d}\bigr),
\end{equation*}
with value $1$ for $j > \ell_d$, negating $\alpha_{\sigma, k}^{(d)}$ for $0 \Le k \Le \ell_d$ in \eqref{eq:d-tilde-expand}. Since $|z_1(\theta_{n_1})| \Le 3/2$ and $t_{\nu_1} \Le 6 P_1$, the $(d, h)$ partial product satisfies
\begin{equation*}
  \prod_{j = 0}^{\ell_d} \max\bigl(1, |\alpha_{\sigma, j}^{(d)}|\bigr) \max\bigl(1, |\alpha_{\sigma, j}^{(h)}|\bigr)
  \Le \exp\biggl(t_{\nu_1} \Bigl(\frac{3}{2} + 1\Bigr) \sum_{j = 0}^{\ell_d} 2^{j - \ell_d}\biggr)
  \Le \exp(30 P_1).
\end{equation*}

(c)~For $v_2 := z_2(\phi_{n_2}) - \widetilde{m}$ and $v_3 := z_3(\psi_{n_3}) - \widetilde{y}$, the top bits $m_{\ell_m} = 1$ and $y_{\ell_y} = 1$ are fixed on \eqref{eq:dyadic-domain}. Separating the top bit moves the constant shift $z_2(\phi_{n_2}) - 1$ into the right half-plane after rotation, keeping its outer scalar factor bounded by $1$. Write $\widetilde{m} = 1 + \delta_m$ and $\widetilde{y} = 1 + \delta_y$, where
\begin{equation*}
  \delta_m := \sum_{j = 0}^{\ell_m - 1} m_j 2^{j - \ell_m} \in [0, 1), \qquad
  \delta_y := \sum_{j = 0}^{\ell_y - 1} y_j 2^{j - \ell_y} \in [0, 1),
\end{equation*}
yielding the shifted denominators
\begin{equation*}
  v_2 = \bigl(z_2(\phi_{n_2}) - 1\bigr) - \delta_m = e^{i \phi_{n_2}} + \frac{1}{2} - \delta_m, \qquad
  v_3 = \bigl(z_3(\psi_{n_3}) - 1\bigr) - \delta_y = e^{i \psi_{n_3}} + \frac{1}{2} - \delta_y.
\end{equation*}
Rotating by $e^{-i \phi_{n_2}}$ and $e^{-i \psi_{n_3}}$ gives
\begin{gather*}
  \operatorname{Re}\bigl(e^{-i \phi_{n_2}} v_2\bigr) \Ge \frac{1}{2}, \qquad
  \bigl|e^{-i \phi_{n_2}} v_2\bigr| \Le \frac{3}{2}, \qquad
  \bigl|\arg\bigl(e^{-i \phi_{n_2}} v_2\bigr)\bigr| \Le \frac{\pi}{6}, \\
  \operatorname{Re}\bigl(e^{-i \phi_{n_2}} (z_2(\phi_{n_2}) - 1)\bigr) = 1 + \frac{1}{2} \cos \phi_{n_2} \Ge \frac{1}{2} > 0,
\end{gather*}
with identical bounds for $v_3$ and $z_3(\psi_{n_3}) - 1$. Hence the rotated Laplace truncation \eqref{eq:laplace-step}--\eqref{eq:laplace-err} with nodes $t_{\nu_2} = e^{\tau_{\nu_2}}$ and $t_{\nu_3} = e^{\tau_{\nu_3}}$ ($0 \Le \nu_2, \nu_3 < L_0$) approximates $v_2^{-1}$ and $v_3^{-1}$ to error $O(2^{-2 P_1})$, and both outer scalar factors satisfy
\begin{equation*}
  \bigl|\exp\bigl(-t_{\nu_2} e^{-i \phi_{n_2}} (z_2(\phi_{n_2}) - 1)\bigr)\bigr| \Le e^{-t_{\nu_2} / 2} \Le 1, \qquad
  \bigl|\exp\bigl(-t_{\nu_3} e^{-i \psi_{n_3}} (z_3(\psi_{n_3}) - 1)\bigr)\bigr| \Le e^{-t_{\nu_3} / 2} \Le 1.
\end{equation*}
The remaining bitwise factors are
\begin{equation*}
  \alpha_{\sigma, j}^{(m)} := \exp\bigl(t_{\nu_2} e^{-i \phi_{n_2}} 2^{j - \ell_m}\bigr) \quad (0 \Le j < \ell_m), \qquad
  \alpha_{\sigma, j}^{(y)} := \exp\bigl(t_{\nu_3} e^{-i \psi_{n_3}} 2^{j - \ell_y}\bigr) \quad (0 \Le j < \ell_y).
\end{equation*}
Set $\alpha_{\sigma, j}^{(m)} := 1$ for $j \Ge \ell_m$ and $\alpha_{\sigma, j}^{(y)} := 1$ for $j \Ge \ell_y$. Each of the two products contributes at most $\exp(6 P_1)$ to the partial product, giving a combined upper bound $\exp(42 P_1) = 2^{O(P_1)}$ and proving \eqref{eq:partial-prod}.

(d)~Set $\mathcal{Q}(\ell)$ to the Cartesian product of indices $\sigma = (n_1, n_2, n_3, \nu_1, \nu_2, \nu_3, k)$ with $0 \Le n_1, n_2, n_3 < L_1$, $0 \Le \nu_1, \nu_2, \nu_3 < L_0$, and $k \in \{-1, 0, \dotsc, \ell_d\}$, giving \mbox{$|\mathcal{Q}(\ell)| = O(M P_1^9)$}. Since each Laplace weight obeys $t_{\nu_a} \eta \Le 6 P_1 \cdot \Theta(1 / P_1) = O(1)$ for $a \in \{1, 2, 3\}$ and $|\ell_m \log 2 + \log z_2(\phi_{n_2})| = O(M)$, every outer scalar satisfies $|\lambda_\sigma| = O(M)$ with an absolute constant. Averaging the uniform $O(2^{-2 P_1})$ reciprocal errors from \eqref{eq:laplace-err} over the $L_1$ Cauchy nodes of \eqref{eq:cauchy-exp}, \eqref{eq:cauchy-log}, and \eqref{eq:cauchy-invlog} yields three factor approximations of magnitudes $O(1)$, $O(M)$, and $O(1)$ with respective errors $O(2^{-2 P_1})$, $O(M \cdot 2^{-2 P_1})$, and $O(2^{-2 P_1})$. Multiplying them gives combined error $O(M \cdot 2^{-2 P_1}) \Le 2^{-P_1}$ for all $M \Ge 16$ and $P_1 \Ge 20 M$ once the implicit constants in $L_1 = \Theta(P_1)$ and $L_0 = \Theta(P_1^2)$ are chosen sufficiently large, establishing \eqref{eq:quad-approx}. Because each $\lambda_\sigma$ and each bitwise factor is an explicit elementary expression in $\pi$, $\log 2$, $\exp$, and $\log$ with exponent magnitude $O(P_1)$ and arguments bounded away from all singularities, power-series evaluation approximates each to error $2^{-P_2}$ in $\poly(M, P_1, P_2)$ time and space.
\end{proof}

We next route the complex bitwise weights through a single $2 \times 2$ integer matrix chain with a Hamming-weight-independent scaling factor, reducing the quadratic signed reconstruction bit-length to linear-precision contractions via small-prime CRT and logarithmic block grouping so that \mbox{Oracle~\ref{ora:btn}} applies by \eqref{eq:btn-cond}.

\needspace{7\baselineskip}
\begin{lemma}
\label{lem:matrix-chain}
Fix integers $r \Ge 1$ and $C_1, C_2, C_3 \Ge 1$, and let $M \Ge 16$ and $s \Ge r M$ be integers. Let $\mathcal{N}_0 = (G_0, \{T_v\})$ be a uniformly polynomial-time evaluable bipartite BTN with $\{0, 1\}$-valued local tensors, and define its support by
\begin{equation}
\label{eq:btn-support}
  \mathcal{D} := \Bigl\{x \in \{0, 1\}^{E(G_0)} : \prod_{v \in V(G_0)} T_v\bigl(x|_{\delta(v)}\bigr) = 1\Bigr\}.
\end{equation}
Assume that the support and graph obey the bounds
\begin{equation*}
  |\mathcal{D}| \Le 2^{C_1 r M}, \qquad
  |E(G_0)| = O(s), \qquad
  \Delta(G_0) \Le \lceil s^{9/10} \rceil.
\end{equation*}

Let $(e_1, \dotsc, e_K)$ be $1 \Le K \Le 8 r M$ distinct designated bit edges of $G_0$, writing $x_t := x(e_t) \in \{0, 1\}$ for the bit assigned to $e_t$. Assume that the ordered list $(e_1, \dotsc, e_K)$ is computable from the instance description in $\poly(s)$ bit time and space, and let $w_1, \dotsc, w_K \in \C$ satisfy
\begin{equation*}
  \prod_{t = 1}^K \max\bigl(1, |w_t|\bigr) \Le 2^{C_2 r^2 M}.
\end{equation*}
For any integer accuracy parameter $1 \Le P_1 \Le C_3 r M$, set the per-factor rounding precision
\begin{equation}
\label{eq:P-choice}
  P_0 := P_1 + (C_1 + 2 C_2 + 10) r^2 M + \lceil \log_2(2 K) \rceil.
\end{equation}

If a single deterministic MTM, given the instance description and $1 \Le t \Le K$, approximates $w_t$ to additive error $2^{-P_0 - 3}$ in $\poly(s)$ bit time and space, then using Oracle~\ref{ora:btn} at linear modulus precision $O(s)$, a deterministic MTM returns a dyadic complex number $\widehat{S} \in 2^{-K P_0} (\Z + i \Z)$ satisfying
\begin{equation}
\label{eq:chain-err}
  \Biggl| \widehat{S} - \sum_{x \in \mathcal{D}} \prod_{t = 1}^K w_t^{x_t} \Biggr| \Le 2^{-P_1},
\end{equation}
in bit time $2^{O(s / \sqrt{\log s})}$ and working space $\poly(s)$ bits, with implied constants depending only on $r$, $C_1$, $C_2$, $C_3$, the graph-size constant of $\mathcal{N}_0$, and the polynomial time and space bounds of the uniform base-network, edge-list, and weight evaluators.
\end{lemma}

\begin{proof}[Proof of Lemma~\ref{lem:matrix-chain}]
(a)~Represent each $u + i v \in \C$ with $u, v \in \R$ by the multiplicative matrix embedding
\begin{equation*}
  \Phi(u + i v) := \begin{pmatrix} u & -v \\ v & u \end{pmatrix},
\end{equation*}
whose first column is $(u, v)^\top$. By hypothesis, approximate each $w_t$ to additive error $2^{-P_0 - 3}$ in $\poly(s)$ bit time and space so that $2^{P_0} \operatorname{Re}(w_t)$ and $2^{P_0} \operatorname{Im}(w_t)$ are known to additive error at most $1/8$, and round each approximation to a nearest integer $u_t, v_t \in \Z$, breaking ties deterministically, for instance by rounding half upward. Setting $\widehat{w}_t := (u_t + i v_t) 2^{-P_0}$ gives
\begin{equation*}
  \bigl|u_t - 2^{P_0} \operatorname{Re}(w_t)\bigr| \Le \frac{5}{8}, \qquad
  \bigl|v_t - 2^{P_0} \operatorname{Im}(w_t)\bigr| \Le \frac{5}{8}, \qquad
  |\widehat{w}_t - w_t| \Le \frac{5 \sqrt{2}}{8} \, 2^{-P_0} < 2^{-P_0}.
\end{equation*}
Let $I_2$ be the $2 \times 2$ identity matrix, set $A_t(0) := 2^{P_0} I_2$ and $A_t(1) := \Phi(u_t + i v_t) = 2^{P_0} \Phi(\widehat{w}_t)$ for $1 \Le t \Le K$, and define the integer numerators
\begin{equation}
\label{eq:matrix-contraction}
  Z_\beta := \sum_{x \in \mathcal{D}} \bigl(A_K(x_K) \dotsm A_1(x_1)\bigr)_{\beta, 0} \in \Z \qquad (\beta \in \{0, 1\}).
\end{equation}
Because every $x \in \mathcal{D}$ carries the same Hamming-weight-independent factor $2^{K P_0}$, these numerators satisfy
\begin{equation}
\label{eq:Z0-Z1}
  Z_0 + i Z_1 = 2^{K P_0} \sum_{x \in \mathcal{D}} \prod_{t = 1}^K \widehat{w}_t^{x_t}.
\end{equation}

Since $|\widehat{w}_t| \Le \max(1, |w_t|) (1 + 2^{-P_0})$ and $K 2^{-P_0} < 1/2$ by \eqref{eq:P-choice}, we have
\begin{equation*}
  \prod_{t = 1}^K \max\bigl(1, |\widehat{w}_t|\bigr)
  \Le (1 + 2^{-P_0})^K 2^{C_2 r^2 M}
  \Le e^{1/2} 2^{C_2 r^2 M}
  < 2 \cdot 2^{C_2 r^2 M}.
\end{equation*}
Setting the signed reconstruction bit-budget $P_{\mathrm{rec}} := K P_0 + (C_1 + 2 C_2 + 10) r^2 M = O(r^3 M^2)$, by \eqref{eq:P-choice} and \eqref{eq:Z0-Z1} the signed integers in \eqref{eq:matrix-contraction} satisfy
\begin{equation}
\label{eq:Z-beta-bound}
  |Z_\beta|
  \Le 2^{K P_0} \Biggl| \sum_{x \in \mathcal{D}} \prod_{t = 1}^K \widehat{w}_t^{x_t} \Biggr|
  \Le 2^{K P_0} |\mathcal{D}| \cdot 2^{C_2 r^2 M + 1}
  < 2^{P_{\mathrm{rec}} - 2}.
\end{equation}

(b)~To compute $Z_0$ and $Z_1$ using only linear modulus precision in Oracle~\ref{ora:btn}, we reconstruct them via the CRT. Scanning integers sequentially by trial division produces in $\poly(P_{\mathrm{rec}}) = \poly(s)$ bit time and space the first $N_{\mathrm{CRT}} := P_{\mathrm{rec}} + 1$ primes $q_1 < q_2 < \dotsb < q_{N_{\mathrm{CRT}}}$. Since every prime is at least $2$, Chebyshev's prime counting bound \citep{montgomery2007multiplicative} gives
\begin{equation}
\label{eq:crt-mod}
  Q_{\mathrm{CRT}} := \prod_{m = 1}^{N_{\mathrm{CRT}}} q_m \Ge 2^{P_{\mathrm{rec}} + 1} > 2^{P_{\mathrm{rec}}}, \qquad
  q_{N_{\mathrm{CRT}}} = O\bigl(P_{\mathrm{rec}} \log(P_{\mathrm{rec}} + 2)\bigr) = \poly(s).
\end{equation}

Fix $\beta \in \{0, 1\}$ and a prime $q$ from this list; by \eqref{eq:crt-mod}, $\log_2 q = O(\log s)$. Set the block width $b_{\mathrm{blk}} := \lceil \log_2 s \rceil$ and partition the $K \Le 8 r M = O(s)$ matrix sites into $B := \lceil K / b_{\mathrm{blk}} \rceil = O(s / \log s)$ contiguous blocks $I_1, \dotsc, I_B$ of size at most $b_{\mathrm{blk}}$. Tap each distinct edge $e_t$ of $\mathcal{N}_0$ via a degree-$3$ fanout vertex and at most two degree-$2$ equality subdivisions from Lemma~\ref{lem:basic-gadgets} so all tapped copies lie on the side opposite to the block vertices. Introduce $B - 1$ Boolean state edges $\xi_1, \dotsc, \xi_{B - 1} \in \{0, 1\}$, subdivided once if needed for bipartiteness, with fixed boundary states $\xi_0 = 0$ and $\xi_B = \beta$. For each block $j \in \{1, \dotsc, B\}$, place a vertex incident to the at most $b_{\mathrm{blk}}$ tapped bit edges $\{e_t : t \in I_j\}$ and its boundary states $(\xi_{j - 1}, \xi_j)$, with local tensor
\begin{equation}
\label{eq:matrix-tensor}
  T_j^{(q)}\bigl(x|_{I_j}, \xi_{j - 1}, \xi_j\bigr)
  := \Biggl(\Biggl(\prod_{t \in I_j}^{\leftarrow} A_t(x_t)\Biggr)_{\xi_j, \xi_{j - 1}} \bmod q\Biggr) \in \{0, 1, \dotsc, q - 1\},
\end{equation}
where $x|_{I_j} := (x_t)_{t \in I_j}$, the ordered product multiplies $A_t(x_t)$ from largest to smallest $t \in I_j$ modulo $q$, and the result is taken as its unique nonnegative residue in $[0, q - 1]$. All base vertices of $\mathcal{N}_0$ keep entries in $\{0, 1\}$.

Since $s \Ge r M \Ge 16$ implies $b_{\mathrm{blk}} + 2 = \lceil \log_2 s \rceil + 2 \Le \lceil s^{9/10} \rceil$, the resulting bipartite network $\mathcal{N}_{q, \beta}$ obeys
\begin{equation*}
  |E(\mathcal{N}_{q, \beta})| = |E(G_0)| + O(K + B) = O(s), \qquad
  \Delta(\mathcal{N}_{q, \beta}) \Le \max\bigl(\Delta(G_0), b_{\mathrm{blk}} + 2, 3\bigr) \Le \lceil s^{9/10} \rceil.
\end{equation*}
Given any block vertex $j$ and its incident bits, evaluating \eqref{eq:matrix-tensor} multiplies at most $b_{\mathrm{blk}}$ explicit $2 \times 2$ integer matrices modulo $q$, whose entries are reduced modulo $q$ from $(u_t, v_t)$ in $\poly(s)$ time, so the family $\{\mathcal{N}_{q, \beta}\}$ is uniformly polynomial-time evaluable. Because every base entry lies in $\{0, 1\}$ and every block entry lies in $[0, q - 1]$, the exact unreduced nonnegative integer contraction $Z_{\mathrm{unred}}^{(q, \beta)} \in \Z_{\Ge 0}$ of $\mathcal{N}_{q, \beta}$ satisfies
\begin{equation}
\label{eq:P-lin}
  0 \Le Z_{\mathrm{unred}}^{(q, \beta)}
  \Le |\mathcal{D}| \cdot 2^{B - 1} \cdot q^B
  \Le 2^{C_1 r M + B (1 + \lceil \log_2 q \rceil)}, \quad
  P_{\mathrm{lin}} := C_1 r M + B \bigl(1 + \lceil \log_2 q \rceil\bigr) + 2 = O(s),
\end{equation}
since $B = O(s / \log s)$ and $\log_2 q = O(\log s)$ give $B \log_2 q = O(s)$. Every parameter of $\mathcal{N}_{q, \beta}$ obeys \eqref{eq:btn-cond} with linear precision $P_{\mathrm{lin}} \Le C' s$ in \eqref{eq:P-lin} for a constant $C' > 0$ depending only on the fixed parameters. Invoking Oracle~\ref{ora:btn} over $\Z / 2^{P_{\mathrm{lin}}} \Z$ recovers $Z_{\mathrm{unred}}^{(q, \beta)}$ without modular wrap-around, and reducing modulo~$q$ yields $Z_{\mathrm{unred}}^{(q, \beta)} \equiv Z_\beta \pmod q$ because expanding the $B - 1$ state sums over $\xi_1, \dotsc, \xi_{B - 1}$ gives \eqref{eq:matrix-contraction} modulo~$q$.

(c)~Iterating over all $N_{\mathrm{CRT}} = P_{\mathrm{rec}} + 1 = \poly(s)$ primes $q$ and reconstructing $Z_\beta \bmod Q_{\mathrm{CRT}}$ via the CRT in $\poly(s)$ bit time and space determines the unique signed integer $Z_\beta \in (-2^{P_{\mathrm{rec}} - 1}, 2^{P_{\mathrm{rec}} - 1})$ by \eqref{eq:Z-beta-bound} and \eqref{eq:crt-mod}. Total bit time is $2 N_{\mathrm{CRT}} \cdot 2^{O(s / \sqrt{\log s})} = 2^{O(s / \sqrt{\log s})}$ in $\poly(s)$ working space. Setting $\widehat{S} := 2^{-K P_0} (Z_0 + i Z_1)$ recovers the rounded sum in \eqref{eq:Z0-Z1} exactly. Finally, telescoping across $1 \Le j \Le K$ and using that the index sets $t < j$ and $t > j$ are disjoint gives
\begin{equation*}
  \Biggl| \prod_{t = 1}^K \widehat{w}_t^{x_t} - \prod_{t = 1}^K w_t^{x_t} \Biggr|
  \Le \sum_{j = 1}^K \Biggl(\prod_{t < j} |\widehat{w}_t|^{x_t}\Biggr) \bigl|\widehat{w}_j - w_j\bigr| \Biggl(\prod_{t > j} |w_t|^{x_t}\Biggr)
  \Le 2 K \cdot 2^{C_2 r^2 M - P_0},
\end{equation*}
and summing over all $|\mathcal{D}| \Le 2^{C_1 r M}$ configurations establishes \eqref{eq:chain-err} by \eqref{eq:P-choice}.
\end{proof}

\needspace{5\baselineskip}
Both Sections~\ref{sec:btn-ap} and~\ref{sec:counting} clear rational denominators using the least common multiple of the first $M$ positive integers, so sufficiently accurate complex approximations round uniquely to the exact rational target.

\begin{lemma}
\label{lem:rounding}
Let $r \Ge 1$ and $M \Ge 1$ be integers, and set $L_M := \operatorname{lcm}(1, 2, \dotsc, M)$. Then $L_M \Le 2^{2 M}$ is computable in $\poly(M)$ bit time and space, and if $S \in \Q$ and $\widehat{S} \in \C$ satisfy $L_M^r S \in \Z$ and $|\widehat{S} - S| \Le 1 / (4 L_M^r)$, then, with $\operatorname{round}$ denoting nearest-integer rounding,
\begin{equation}
\label{eq:exact-round}
  S = L_M^{-r} \operatorname{round}\bigl(L_M^r \operatorname{Re}(\widehat{S})\bigr).
\end{equation}
\end{lemma}

\begin{proof}[Proof of Lemma~\ref{lem:rounding}]
For integers $1 \Le a \Le b$ and any prime $p$ with maximal power $p^c \Le a + b$, either $p^c \Le b$ (so $p^c \mid L_b$) or $b < p^c \Le a + b \Le p b$, in which case $p^{c - 1} \mid L_b$ and adding $a, b < p^c$ produces a base-$p$ carry into position $c$, giving $p \mid \binom{a + b}{a}$ by Kummer's theorem; hence $L_{a + b} \mid L_b \binom{a + b}{a}$. Strong induction from $L_1 = 1$ and $L_2 = 2$, using $\binom{2 m}{m} \Le 4^m$ and $\binom{2 m + 1}{m} \Le 4^m$, yields
\begin{equation*}
  L_M \Le 4^M = 2^{2 M}
\end{equation*}
for all $M \Ge 1$ (cf.\ Chebyshev's estimate in \citet[Section~2.2]{montgomery2007multiplicative}), and Euclidean $\gcd$ computes $L_M$ in $\poly(M)$ bit time and space. Since $S \in \R$,
\begin{equation*}
  \bigl|L_M^r \operatorname{Re}(\widehat{S}) - L_M^r S\bigr|
  \Le L_M^r |\widehat{S} - S|
  \Le \frac{1}{4} < \frac{1}{2},
\end{equation*}
so rounding recovers the integer $L_M^r S$ uniquely.
\end{proof}

\section{Subexponential algorithm for Dirichlet's least prime}
\label{sec:btn-ap}

We now construct Algorithm~\ref{alg:btn-ap} and prove Theorem~\ref{thm:btn-ap} using Oracle~\ref{ora:btn} and the unconditional Linnik bound $p(N, k) \Le C_0 N^{5}$ of \citet{xylouris2018linnik}, where $C_0 \Ge 1$ is an absolute constant, without invoking Oracle~\ref{ora:grh}.

\subsection{Monotone prime-power filter and weighted sums}
\label{subsec:F30}

\begin{definition}
\label{def:F30}
For coprime integers $1 \Le k < N$ with $N \Ge 2$ and integers $T, j \Ge 1$, define the weighted progression sum and the $8$-term prime-power filter, summed over positive $j \mid 30$, as follows:
\begin{equation}
\label{eq:F30-def}
  \Pi_j(T; N, k) := \sum_{\substack{2 \Le n \Le \lfloor T^{1 / j} \rfloor \\ n^j \equiv k \pmod N}} \frac{\Lambda(n)}{\log n}, \qquad
  F_{30}(T; N, k) := \sum_{j \mid 30} \frac{\mu(j)}{j} \Pi_j(T; N, k).
\end{equation}
\end{definition}

\begin{lemma}
\label{lem:F30-monotone}
For all coprime integers $1 \Le k < N$ and every integer $T \Ge 1$,
\begin{equation}
\label{eq:F30-weights}
  F_{30}(T; N, k) = \sum_{\substack{p^\nu \Le T \\ p^\nu \equiv k \pmod N}} c_\nu, \qquad
  c_\nu := \frac{1}{\nu} \ind_{\gcd(\nu, 30) = 1} \Ge 0,
\end{equation}
where $p$ ranges over primes and $\nu \in \Z_{\Ge 1}$. In particular, $c_1 = 1$, $c_\nu = 0$ for $2 \Le \nu \Le 6$, $F_{30}(T; N, k)$ is non-decreasing in $T$, and every strict jump occurs at a prime or at a prime power $p^\nu$ with $\nu \Ge 7$.
\end{lemma}

\begin{proof}[Proof of Lemma~\ref{lem:F30-monotone}]
In \eqref{eq:F30-def}, an integer $n$ contributes to $\Pi_j(T; N, k)$ precisely when $n = p^m$ is a prime power with $p$ prime, $m \Ge 1$, $p^{m j} \Le T$, and $p^{m j} \equiv k \pmod N$, contributing $1 / m$. Writing $\nu := m j$, the net coefficient of a prime power $p^\nu \Le T$ with $p^\nu \equiv k \pmod N$ in $F_{30}(T; N, k)$ is
\begin{equation*}
  c_\nu = \sum_{j \mid \gcd(\nu, 30)} \frac{\mu(j)}{j} \cdot \frac{1}{\nu / j}
  = \frac{1}{\nu} \sum_{j \mid \gcd(\nu, 30)} \mu(j)
  = \frac{1}{\nu} \ind_{\gcd(\nu, 30) = 1}.
\end{equation*}
Every integer $\nu \in \{2, 3, 4, 5, 6\}$ shares a prime factor with $30 = 2 \cdot 3 \cdot 5$, so $c_\nu = 0$ for $2 \Le \nu \Le 6$ while $c_1 = 1$ and $c_\nu \Ge 0$ for all $\nu \Ge 1$, establishing \eqref{eq:F30-weights}.
\end{proof}

\needspace{5\baselineskip}
Because every divisor $j \mid 30$ is bounded by the constant $30$, at bit-width $M_T := \max\bigl(M, \lfloor \log_2 T \rfloor + 1\bigr)$ the modular powering gadget of Lemma~\ref{lem:power-gadget} encodes $n^j \equiv k \pmod N$ in strictly $O(M_T)$ edges, specializing to $O(M)$ at the least-prime search horizon and avoiding any $\log\log M_T$ factor in the exponent.

\begin{lemma}
\label{lem:eval-Pi-j}
Let $1 \Le k < N$ be coprime, $T \Ge 1$ an integer, and $j \mid 30$, with \mbox{$M_T := \max\bigl(M, \lfloor \log_2 T \rfloor + 1\bigr)$}. Using Oracle~\ref{ora:btn}, a deterministic MTM computes the exact rational value $\Pi_j(T; N, k)$ in \eqref{eq:F30-def} in bit time $2^{O(M_T / \sqrt{\log M_T})}$ and working space $\poly(M_T)$ bits.
\end{lemma}

\begin{proof}[Proof of Lemma~\ref{lem:eval-Pi-j}]
(a)~If $T < 2^j$, return $0$. Let $M_0 \Ge 16$ be a sufficiently large absolute constant so that, taking size parameter $s = M'$, the degree condition in \eqref{eq:btn-cond} of Oracle~\ref{ora:btn} and the error estimates below hold for all $M' \Ge M_0$. If $M_T < M_0$, evaluate \eqref{eq:F30-def} directly in $O(1)$ bit time.

Assume $M_T \Ge M_0$. Compute $U := \lfloor T^{1 / j} \rfloor$ by binary search in $\poly(M_T)$ time, and set the bit-width
\begin{equation*}
  M' := \max\bigl(\lfloor \log_2 U \rfloor + 1, M, M_0\bigr) + 1 \Le M_T + 1 = O(M_T),
\end{equation*}
so every integer in $[0, \max(U, N)]$ is representable in $M'$ bits in $[0, 2^{M'} - 1]$ and $M' > M_0$. Test $n \in \{2, 3\}$ against $n \Le U$ and $n^j \equiv k \pmod N$ to obtain their exact contribution $S_0^{(j)} \in \{0, 1, 2\}$; if $U < 4$, return $S_0^{(j)}$.

For $4 \Le n \Le U$, the von Mangoldt identity $\Lambda(n) = \sum_{d m = n} \mu(d) \log m$ \citep{montgomery2007multiplicative} separates $d = 1$ from $d, m \Ge 2$; because the $m = 1$ term vanishes from $\log 1 = 0$, this yields
\begin{equation}
\label{eq:pi-j-split}
\begin{aligned}
  \Pi_j(T; N, k) &= S_0^{(j)} + S_1^{(j)} + \Sigma^{(j)}, \qquad
  S_1^{(j)} := \#\bigl\{4 \Le n \Le U : n^j \equiv k \pmod N\bigr\}, \\
  \Sigma^{(j)} &:= \sum_{\substack{4 \Le n \Le U,\; n^j \equiv k \pmod N \\ d m = n,\; d, m \Ge 2}} \mu(d) \frac{\log m}{\log n}.
\end{aligned}
\end{equation}

(b)~For $j = 1$, one division computes $S_1^{(1)}$ in \eqref{eq:pi-j-split} in $O(\MZ(M_T))$ bit time. For $j \Ge 2$ with $j \mid 30$, enforce \mbox{$4 \Le n \Le U$} via Lemma~\ref{lem:basic-gadgets} and $n^j \equiv k \pmod N$ via Lemma~\ref{lem:power-gadget} at bit-width $M'$. This indicator BTN satisfies \eqref{eq:btn-cond} with $O(M') = O(M_T)$ edges and maximum degree $O(\sqrt{M' \log M'})$. Because $0 \Le S_1^{(j)} \Le U < 2^{2 M'}$, contracting \eqref{eq:btn-contraction} over $\Z / 2^{2 M'} \Z$ via Oracle~\ref{ora:btn} computes $S_1^{(j)}$ in time $2^{O(M_T / \sqrt{\log M_T})}$ and $\poly(M_T)$ space.

(c)~To compute $\Sigma^{(j)}$, substitute \eqref{eq:ramanujan-mu} of Lemma~\ref{lem:bezout} to express $\Sigma^{(j)}$ as the sum of $W(d, h, m, n)$ in \eqref{eq:W-def} with $y = n$ over all tuples $(n, d, m, h, u, v)$ obeying $4 \Le n \Le U$, $n^j \equiv k \pmod N$, $d m = n$, $d, m \Ge 2$, $1 \Le h < d$, and \eqref{eq:bezout-bounds}. Build the base indicator BTN using Lemma~\ref{lem:power-gadget}, three copies of Lemma~\ref{lem:fft-mul}, and Lemma~\ref{lem:basic-gadgets}. Clamp the upper $M'$ bits of $d m = n$ to $0$, enforce $h < d$ explicitly via Lemma~\ref{lem:basic-gadgets}, and enforce $u h = v d + 1$ by coupling two $M'$-bit products through a $2 M'$-bit $+1$ shift; note that $0 \Le v < h$ in \eqref{eq:bezout-bounds} automatically forces $h \Ge 1$. This shift is overflow-free because
\begin{equation*}
  v d + 1 \Le (2^{M'} - 2)(2^{M'} - 1) + 1 < 2^{2 M'}.
\end{equation*}
Because every internal gadget has unit multiplicity, projection onto the witness wires is a bijection from the support \eqref{eq:btn-support} onto the admissible tuples; each triple $(d, m, h)$ uniquely fixes $n = d m$ and determines at most one pair $(u, v)$ by Lemma~\ref{lem:bezout}, giving
\begin{equation}
\label{eq:pi-j-support}
  |\mathcal{D}| \Le 2^{3 M'}, \qquad
  |E| = O(M'), \qquad
  \Delta = O(\sqrt{M' \log M'}).
\end{equation}

(d)~Partition the domain over the $O((M')^3)$ dyadic box triples $\ell = (\ell_d, \ell_m, \ell_n)$ of \eqref{eq:dyadic-domain}, where $\ell_n$ plays the role of $\ell_y$ at $y = n$, by clamping bits $\ell_d, \ell_m, \ell_n$ to $1$ and all higher bits to $0$ on $d, m, n$, respectively, while retaining $1 \Le h < d$. Applying Lemma~\ref{lem:quad-decomp} with $P_1 = 20 M'$ on each box yields $O((M')^{13})$ outer sub-calls indexed by pairs $(\ell, \sigma)$ with $\sigma \in \mathcal{Q}(\ell)$ and $|\lambda_{\ell, \sigma}| = O(M')$, where $\lambda_{\ell, \sigma}$ denotes the scalar $\lambda_\sigma$ of Lemma~\ref{lem:quad-decomp} on box $\ell$. With $P_0$ defined by \eqref{eq:P-choice}, evaluating Lemma~\ref{lem:quad-decomp} at $P_2 = P_0 + 3 = \poly(M')$ supplies the $2^{-P_0 - 3}$ approximability required by Lemma~\ref{lem:matrix-chain}, while \eqref{eq:partial-prod} of Lemma~\ref{lem:quad-decomp} and $840 \log_2 e < 1212$ show that each sub-call $(\ell, \sigma)$ satisfies Lemma~\ref{lem:matrix-chain} at bit-width $M'$ with
\begin{equation*}
\begin{aligned}
  \exp(42 P_1) &= \exp(840 M') < 2^{1212 M'}, \qquad K = 4 M', \qquad P_1 = 20 M', \\
  C_1 &= 3, \qquad C_2 = 1212, \qquad C_3 = 20.
\end{aligned}
\end{equation*}
Evaluating each sub-call $(\ell, \sigma)$ via Lemma~\ref{lem:matrix-chain} at size parameter $s = M'$ uses Oracle~\ref{ora:btn} at linear modulus precision $O(M')$ in bit time $2^{O(M' / \sqrt{\log M'})}$ and $\poly(M')$ working space, returning a dyadic value $\widehat{S}_{\ell, \sigma} \in 2^{-K P_0} (\Z + i \Z)$ obeying $|\widehat{S}_{\ell, \sigma}| \Le 2^{(C_1 + C_2) M' + 1}$ by \eqref{eq:pi-j-support}, \eqref{eq:partial-prod}, and \eqref{eq:chain-err}. Evaluate each $\lambda_{\ell, \sigma}$ via Lemma~\ref{lem:quad-decomp} to a complex dyadic approximation $\widehat{\lambda}_{\ell, \sigma} \in 2^{-P_0 - 2} (\Z + i \Z)$ with absolute error at most $2^{-P_0}$ in $\poly(M')$ bit time and space. Take the exact real part $\operatorname{Re}(\widehat{\lambda}_{\ell, \sigma} \widehat{S}_{\ell, \sigma})$ of each dyadic product over the common denominator $2^{(K + 1) P_0 + 2}$ and sum in a single $O((M')^2)$-bit signed integer accumulator. Projection onto $\R$ does not increase approximation error and suffices for Lemma~\ref{lem:rounding}; exact integer accumulation incurs zero rounding drift across sub-calls and, by \eqref{eq:P-choice}, per-call scalar-approximation error at most
\begin{equation*}
  2^{-P_0} \cdot 2^{(C_1 + C_2) M' + 1} < 2^{-20 M'}.
\end{equation*}

Because $M' > M_0$, $L_{M'} \Le 2^{2 M'}$ by Lemma~\ref{lem:rounding}, and $|\mathcal{D}| \Le 2^{3 M'}$ by \eqref{eq:pi-j-support}, the total quadrature truncation error from \eqref{eq:quad-approx} and the combined $|\lambda_{\ell, \sigma}|$-weighted matrix-chain errors from \eqref{eq:chain-err} and scalar-approximation errors above each lie strictly below $1 / (8 L_{M'})$:
\begin{equation*}
  O\bigl(2^{3 M'} \cdot 2^{-20 M'}\bigr) < \frac{1}{8 L_{M'}}, \qquad
  O\bigl((M')^{14} \cdot 2^{-20 M'}\bigr) < \frac{1}{8 L_{M'}}.
\end{equation*}
Adding the exact integer $S_0^{(j)} + S_1^{(j)}$ of \eqref{eq:pi-j-split} to the accumulated approximation of $\Sigma^{(j)}$ gives an approximation to $\Pi_j(T; N, k)$ within $1 / (4 L_{M'})$. Every prime power $n = p^\nu \Le U < 2^{M'}$ satisfies $1 \Le \nu < M'$ and hence $\nu \mid L_{M'}$, giving $L_{M'} \Pi_j(T; N, k) \in \Z$. Since $M' \Le M_T + 1$ and $x \mapsto x / \sqrt{\log x}$ increases on $x \Ge 16$, Lemma~\ref{lem:rounding} and \eqref{eq:exact-round} recover $\Pi_j(T; N, k)$ in bit time
\begin{equation*}
  O\bigl((M')^{13}\bigr) \cdot 2^{O(M' / \sqrt{\log M'})} = 2^{O(M_T / \sqrt{\log M_T})},
\end{equation*}
reusing $\poly(M_T)$ bits of working space across all outer sub-calls.
\end{proof}

\needspace{5\baselineskip}
\subsection{Prime-power skipping and binary search}
\label{subsec:btn-alg}

To show that the number of surviving composite prime powers $p^\nu$ with $\nu \Ge 7$ of $F_{30}$ in \eqref{eq:F30-weights} has a strictly smaller exponent than the contraction time bound of Lemma~\ref{lem:eval-Pi-j}, we bound their count unconditionally.

\begin{lemma}
\label{lem:ap-skip}
For any fixed constant $A \Ge 1$, let $1 \Le k < N$ be coprime integers with $N \Ge 16$, and let $1 \Le T \Le A N^{5}$ be an integer. Then the number of proper prime powers $p^\nu \Le T$ satisfying $p^\nu \equiv k \pmod N$ and $\nu \Ge 7$ is at most $2^{O_A(M \log\log M / \log M)}$, where the implied constant depends only on $A$.
\end{lemma}

\begin{proof}[Proof of Lemma~\ref{lem:ap-skip}]
Split $7 \Le \nu \Le \lfloor \log_2 T \rfloor = O_A(M)$ at $\nu_0 := \lceil (\log M)^2 \rceil$. For $7 \Le \nu \Le \nu_0$, because $\gcd(k, N) = 1$, solutions $x \in (\Z / N \Z)^\times$ to $x^\nu \equiv k \pmod N$ decompose by the CRT across exact prime-power divisors $q^f \parallel N$, where $q$ is prime, $f \Ge 1$, $q^f \mid N$, and $q^{f + 1} \nmid N$. For odd $q$, the group $(\Z / q^f \Z)^\times$ is cyclic and admits at most $\gcd(\nu, \varphi(q^f)) \Le \nu$ solutions. For $q = 2$, $(\Z / 2^f \Z)^\times$ has order at most $2$ when $f \in \{1, 2\}$ and is isomorphic to $(\Z / 2 \Z) \times (\Z / 2^{f - 2} \Z)$ when $f \Ge 3$, admitting at most $2 \nu$ solutions in either case. Combining all factors yields at most $2 \nu^{\omega(N)}$ residue classes modulo $N$, where $\omega(N)$ denotes the number of distinct prime divisors of $N$. Since $T \Le A N^{5}$, $A \Ge 1$, and $\nu \Ge 7$, each base obeys
\begin{equation*}
  p \Le T^{1 / \nu} \Le A^{1 / 7} N^{5 / 7} \Le A N,
\end{equation*}
placing at most $\lceil A \rceil$ integers $p$ in each residue class. Using $\omega(N) = O(M / \log M)$ \citep{montgomery2007multiplicative}, summing over $7 \Le \nu \Le \nu_0$ bounds the count of such prime powers by
\begin{equation*}
  \sum_{\nu = 7}^{\nu_0} 2 \lceil A \rceil \nu^{\omega(N)}
  \Le 2 \lceil A \rceil \nu_0 \cdot \nu_0^{O(M / \log M)}
  = 2^{O_A(M \log\log M / \log M)}.
\end{equation*}

For $\nu_0 < \nu \Le \lfloor \log_2 T \rfloor$, every base obeys
\begin{equation*}
  p \Le T^{1 / \nu} \Le \bigl(A N^{5}\bigr)^{1 / (\log M)^2} = 2^{O_A(M / (\log M)^2)}.
\end{equation*}
Summing over all $O_A(M)$ exponents gives $O_A(M) \cdot 2^{O_A(M / (\log M)^2)}$ prime powers, which is absorbed into $2^{O_A(M \log\log M / \log M)}$ since $1 / (\log M)^2 = o(\log\log M / \log M)$.
\end{proof}

\begin{figure}[!t]
\centering
\includegraphics[width=0.96\linewidth]{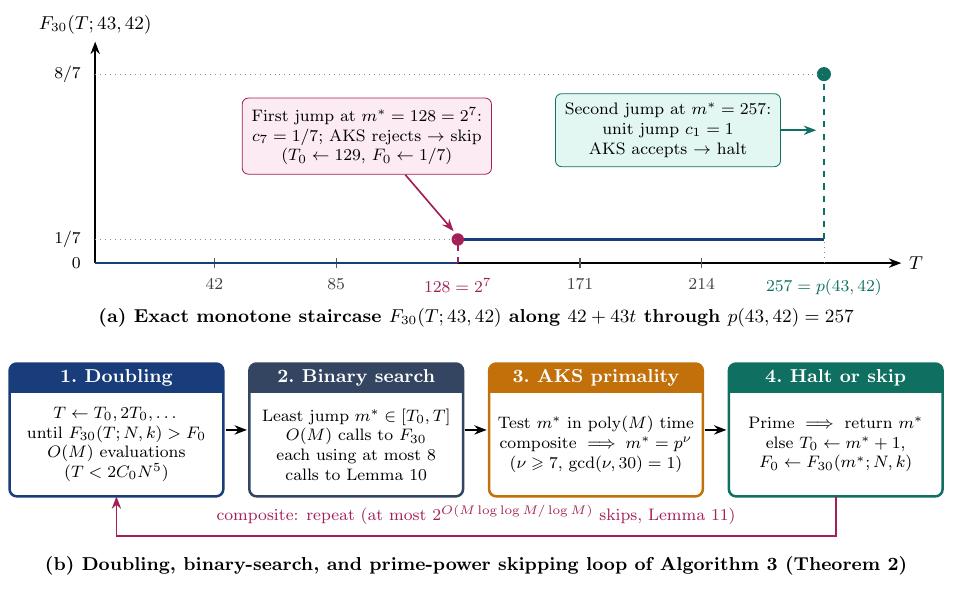}
\caption{Algorithm~\ref{alg:btn-ap} search structure: (a)~monotone staircase $F_{30}(T; 43, 42)$ of \mbox{\eqref{eq:F30-def}--\eqref{eq:F30-weights}} with candidate ticks through $T = 257$, and (b)~outer loop combining doubling, binary search using the evaluations of Lemma~\ref{lem:eval-Pi-j}, AKS testing, and prime-power skipping (Lemma~\ref{lem:ap-skip}).}
\label{fig:f30-search}
\end{figure}

Algorithm~\ref{alg:btn-ap} locates $p(N, k)$ via Oracle~\ref{ora:btn} by pairing exponential doubling and binary search on $F_{30}$ with the AKS primality test. As an illustration for $(N, k) = (43, 42)$, along the progression $42, 85, 128, 171, 214, 257$, the filter $F_{30}(T; 43, 42)$ first jumps by $c_7 = 1 / 7$ at the composite prime power $128 = 2^7$, which Algorithm~\ref{alg:btn-ap} skips before halting at the unit jump $c_1 = 1$ at $p(43, 42) = 257$ (Figure~\ref{fig:f30-search}).

\begin{algorithm}[!htb]
\caption{Deterministic computation of $p(N, k)$ via Boolean tensor contraction}
\label{alg:btn-ap}
\KwIn{Coprime integers $1 \Le k < N$ with $N \Ge 2$.}
\KwOut{Least prime $p(N, k) \equiv k \pmod N$.}
\If{$N < 16$}{
  Scan $k + t N$ for $t = 0, 1, \dotsc$ and \Return{the least prime}\;
}
$T_0 \gets \max(2, k)$\;
$F_0 \gets 0$\;
\While{\texttt{true}}{
  $T \gets T_0$\;
  \While(\tcp*[f]{evaluate $F_{30}$ via \eqref{eq:F30-def} and Lemma~\ref{lem:eval-Pi-j}}){$F_{30}(T; N, k) \Le F_0$}{
    $T \gets 2 T$\;
  }
  Binary search on $[T_0, T]$ for the least integer $m^*$ with $F_{30}(m^*; N, k) > F_0$\;
  Test primality of $m^*$ with the AKS test \citep{agrawal2004primes}\;
  \lIf{$m^*$ is prime}{\Return{$m^*$}}
  $T_0 \gets m^* + 1$\;
  $F_0 \gets F_{30}(m^*; N, k)$\;
}
\end{algorithm}

\needspace{6\baselineskip}
\begin{theorem}
\label{thm:btn-ap}
Under Oracle~\ref{ora:btn}, Algorithm~\ref{alg:btn-ap} computes $p(N, k)$ for coprime integers $1 \Le k < N$ with $N \Ge 2$ on a deterministic MTM with worst-case cost
\begin{equation}
\label{eq:btn-ap-time}
  \text{time } 2^{O(M / \sqrt{\log M})} = N^{o(1)} \text{ bit operations}, \qquad
  \text{space } \poly(M) \text{ bits.}
\end{equation}
\end{theorem}

\begin{proof}[Proof of Theorem~\ref{thm:btn-ap}]
Recall that $p(N, k) \Le C_0 N^{5}$ by \citet{xylouris2018linnik}. For $N < 16$, the direct scan returns $p(N, k)$ in $O(1)$ bit time. For $N \Ge 16$, Algorithm~\ref{alg:btn-ap} maintains at the start of every outer iteration the loop invariant $T_0 \Le p(N, k)$, $F_0 = F_{30}(T_0 - 1; N, k)$, and no prime below $T_0$ is congruent to $k \pmod N$. This invariant holds initially at $T_0 = \max(2, k)$ and $F_0 = 0$ because every prime power $p^\nu \equiv k \pmod N$ satisfies $p^\nu \Ge \max(2, k)$. By \eqref{eq:F30-weights}, $F_{30}(T; N, k)$ is non-decreasing and increases by $+1$ at $T = p(N, k)$, so
\begin{equation*}
  F_{30}\bigl(p(N, k); N, k\bigr) \Ge F_0 + 1 > F_0, \qquad
  T < 2 p(N, k) \Le 2 C_0 N^{5}, \qquad
  M_T = \max\bigl(M, \lfloor \log_2 T \rfloor + 1\bigr) = O(M),
\end{equation*}
uniformly for all $N \Ge 16$ when the doubling loop terminates, with $M_T$ as in Lemma~\ref{lem:eval-Pi-j}. The binary search therefore returns the least jump point $m^* \in [T_0, p(N, k)]$, which by \eqref{eq:F30-weights} is either $p(N, k)$ or a proper prime power $p^\nu \equiv k \pmod N$ with $\nu \Ge 7$ and $\gcd(\nu, 30) = 1$. If $m^*$ is composite, updating $T_0 \gets m^* + 1$ and $F_0 \gets F_{30}(m^*; N, k)$ preserves the invariant, so Algorithm~\ref{alg:btn-ap} halts precisely at $m^* = p(N, k)$.

By Lemma~\ref{lem:ap-skip} with $A = 2 C_0$, the outer loop executes at most $1 + 2^{O(M \log\log M / \log M)}$ iterations. Each iteration makes $O(M)$ evaluations of $F_{30}$, with at most $8$ calls to Lemma~\ref{lem:eval-Pi-j} per evaluation via \eqref{eq:F30-def}, combined and compared as exact rationals in $\poly(M)$ bit time, plus one $\poly(M)$-time AKS primality check, reusing $\poly(M)$ working space. Total bit time is
\begin{equation*}
  2^{O(M \log\log M / \log M)} \cdot O(M) \cdot 2^{O(M / \sqrt{\log M})} = 2^{O(M / \sqrt{\log M})},
\end{equation*}
since $\log\log M / \log M = o(1 / \sqrt{\log M})$, establishing \eqref{eq:btn-ap-time}.
\end{proof}

\begin{remark}
\label{rem:next-prime-comparison}
Computing $p(N, k)$ in Theorem~\ref{thm:btn-ap} closely parallels computing a prime in $(N, 2 N]$ in \citet{ni2026prime}, where Bertrand's postulate replaces Linnik's theorem. Within our own Oracle~\ref{ora:btn} and $\poly(M)$-space framework, Corollary~\ref{cor:pi-ap} of Section~\ref{sec:counting}, derived independently of Theorem~\ref{thm:btn-ap}, yields a second deterministic algorithm for $p(N, k)$ with the same bit-time and $\poly(M)$-space bounds. One simply doubles $T$ until $\pi(T; N, k) > 0$ and binary-searches the first positive prefix below Linnik's $O(N^5)$ horizon in $O(M)$ calls, reusing $\poly(M)$ working space. Algorithm~\ref{alg:btn-ap} gives an independent direct route in the same $2^{O(M / \sqrt{\log M})}$ time and $\poly(M)$ space. It combines the bounded-exponent monotone filter $F_{30}$ of Definition~\ref{def:F30} and Lemma~\ref{lem:F30-monotone}, the uniform linear-edge modular powering of Lemmas~\ref{lem:fft-prime}--\ref{lem:power-gadget}, and the Chinese Remainder Theorem root counting of Lemma~\ref{lem:ap-skip} to absorb surviving high prime-power skips.
\end{remark}

\section{Extension to affine prime-pattern counting}
\label{sec:counting}

The linear-edge tensor and quadrature machinery of Section~\ref{sec:engine} extends directly from $r = 1$ least-prime search to exact prime-pattern counting over $r \Ge 1$ coupled affine forms. Throughout this section, $M \Ge 3$ denotes the affine height parameter of Definition~\ref{def:affine-counts}.

\begin{definition}
\label{def:affine-counts}
Fix integers $r \Ge 1$, $N \Ge 1$, and $M \Ge 3$, ensuring $\log M > 1$ and $\log\log M > 0$, positive integer slopes $a = (a_1, \dotsc, a_r) \in \Z_{> 0}^r$, and integer shifts $b = (b_1, \dotsc, b_r) \in \Z^r$ satisfying
\begin{equation}
\label{eq:affine-bound}
  \max_{1 \Le i \Le r} \bigl(a_i N + |b_i|\bigr) \Le 2^M.
\end{equation}
Summing over integers $n, y_1, \dotsc, y_r$, define the affine prime-pattern count and, for $(j_1, \dotsc, j_r) \in \Z_{\Ge 1}^r$, the weighted prime-power correlation sum
\begin{align}
\label{eq:pi-ab-def}
  \pi_{a, b}(N) &:= \#\bigl\{1 \Le n \Le N : a_1 n + b_1, \dotsc, a_r n + b_r \text{ are all prime}\bigr\}, \\
\label{eq:Pi-ab-def}
  \Pi_{a, b}^{(j_1, \dotsc, j_r)}(N) &:= \sum_{\substack{1 \Le n \Le N,\; y_1, \dotsc, y_r \Ge 2 \\ a_i n + b_i = y_i^{j_i} \; (1 \Le i \Le r)}} \prod_{i = 1}^r \frac{\Lambda(y_i)}{\log y_i}.
\end{align}
\end{definition}

\needspace{5\baselineskip}
\begin{lemma}
\label{lem:coupled-eval}
Let $r, N, a, b, M$ be as in Definition~\ref{def:affine-counts}, satisfying \eqref{eq:affine-bound}, and let $1 \Le j_1, \dotsc, j_r \Le M$ be integers. Using Oracle~\ref{ora:btn}, a deterministic MTM computes the exact rational value $\Pi_{a, b}^{(j_1, \dotsc, j_r)}(N)$ in \eqref{eq:Pi-ab-def} in
\begin{equation*}
  \text{bit time } 2^{O(M / \sqrt{\log M})}, \qquad
  \text{working space } \poly(M) \text{ bits,}
\end{equation*}
where implied constants depend only on $r$.
\end{lemma}

\begin{proof}[Proof of Lemma~\ref{lem:coupled-eval}]
(a)~Let $M_0(r) \Ge 16$ be a sufficiently large constant depending only on $r$ so that, for size parameter $s = r M'$ with $M' := M + 1$, the degree condition in \eqref{eq:btn-cond} of Oracle~\ref{ora:btn} and the rounding-error inequalities below hold for all $M \Ge M_0(r)$. When $M < M_0(r)$, direct enumeration over $1 \Le n \Le N \Le 2^{M_0(r)}$ computes \eqref{eq:Pi-ab-def} in $O_r(1)$ bit time.

Assume now $M \Ge M_0(r)$. Any $n \in [1, N]$ for which some coordinate satisfies $a_i n + b_i = y_i^{j_i}$ with $y_i \in \{2, 3\}$ is uniquely determined by $n = (y_i^{j_i} - b_i) / a_i$. Across all $1 \Le i \Le r$ and $y_i \in \{2, 3\}$, there are at most $2 r$ such integer candidates in $[1, N]$; enumerate and deduplicate them, form $x_i := a_i n + b_i$ for each $1 \Le i \Le r$, and reject $n$ if any $x_i < 2$. For each surviving coordinate $x_i \Ge 2$, extract its primitive base $p_i \Ge 2$ and maximal perfect-power exponent $\nu_i \Ge 1$, taking $\nu_i = 1$ if $x_i$ is not a proper power, via \citet{bernstein1998detecting}, and test primality of $p_i$ via \citet{agrawal2004primes} in $\poly(M)$ bit time. Reject $n$ if any $p_i$ is composite or if $j_i \nmid \nu_i$; otherwise add $\prod_{i = 1}^r (j_i / \nu_i)$ to form their exact rational contribution $S_0$, which satisfies $L_M^r S_0 \in \Z$ since $1 \Le \nu_i / j_i \Le M$.

For the remaining indices with every $y_i \Ge 4$, expand each von Mangoldt factor as
\begin{equation}
\label{eq:von-mangoldt-exp}
  \frac{\Lambda(y_i)}{\log y_i} = 1 + \sum_{\substack{d_i m_i = y_i \\ d_i, m_i \Ge 2}} \mu(d_i) \frac{\log m_i}{\log y_i},
\end{equation}
substitute \eqref{eq:ramanujan-mu} of Lemma~\ref{lem:bezout} into \eqref{eq:von-mangoldt-exp}, and distribute the product over all $2^r$ subsets $I \subseteq \{1, \dotsc, r\}$:
\begin{equation}
\label{eq:subset-exp}
  \Pi_{a, b}^{(j_1, \dotsc, j_r)}(N) = S_0 + \sum_{I \subseteq \{1, \dotsc, r\}} \Sigma_I,
\end{equation}
where $\Sigma_I$ sums $\prod_{i \in I} W(d_i, h_i, m_i, y_i)$ in \eqref{eq:W-def} over the domain $\mathcal{D}_I$ of tuples consisting of $n \in [1, N]$, $y_1, \dotsc, y_r \in [4, 2^M]$ with $y_i^{j_i} = a_i n + b_i$, and for each $i \in I$ the factor pair $(d_i, m_i)$ and coprimality witness $(h_i, u_i, v_i)$ with $d_i m_i = y_i$, $d_i, m_i \Ge 2$, $1 \Le h_i < d_i$, and \eqref{eq:bezout-bounds}.

(b)~With internal wire bit-width $M' = M + 1$, every integer in $[0, 2^M]$, including $2^M$ and $|b_i|$, is representable in $M'$ bits in $[0, 2^{M'} - 1]$. Build the indicator BTN $\mathcal{N}_I$ over $M'$-bit wires by attaching the range constraint $1 \Le n \Le N$ via Lemma~\ref{lem:basic-gadgets} and fanning out $n$ across all $r$ blocks via a binary tree of degree-$3$ fanout vertices from Lemma~\ref{lem:basic-gadgets}, keeping fanout degree $3$ independent of $r$. For each coordinate $i$, introduce $M'$-bit intermediate wires $z_i$ and $w_i$. Enforce $z_i = a_i n$ via Lemma~\ref{lem:fft-mul} with upper $M'$ bits clamped to $0$, which is overflow-free because $a_i n \Le 2^M < 2^{M'}$, and enforce the affine shift $w_i = z_i + b_i$ via Lemma~\ref{lem:basic-gadgets}. By \eqref{eq:affine-bound}, both $|b_i| \Le 2^M < 2^{M'}$ and $a_i n + b_i \Le 2^M < 2^{M'}$, so the shift is overflow-free and rejects $a_i n + b_i < 0$. Finally, attach the $O(M')$-edge exact powering gadget $y_i^{j_i} = w_i$ of Lemma~\ref{lem:power-gadget} and enforce $4 \Le y_i \Le 2^M$ via Lemma~\ref{lem:basic-gadgets}.

For each $i \in I$, attach three copies of Lemma~\ref{lem:fft-mul}, a $2 M'$-bit $+1$ shift, and range and strict-comparison gadgets from Lemma~\ref{lem:basic-gadgets} to enforce $d_i m_i = y_i$ with upper $M'$ bits clamped to $0$, $d_i, m_i \Ge 2$, $h_i < d_i$, and \eqref{eq:bezout-bounds}; here $0 \Le v_i < h_i$ automatically forces $h_i \Ge 1$. Because every internal gadget has unit multiplicity, projection onto the witness wires is a bijection from the support \eqref{eq:btn-support} of $\mathcal{N}_I$ onto $\mathcal{D}_I$; each admissible $n \in [1, N]$ fixes $y_1, \dotsc, y_r$ and each pair $(d_i, h_i)$ determines at most one triple $(m_i, u_i, v_i)$ by Lemma~\ref{lem:bezout}, giving
\begin{equation}
\label{eq:coupled-support}
  |\mathcal{D}_I| \Le 2^{(2 |I| + 1) M'}, \qquad
  |E(\mathcal{N}_I)| = O(s) = O(r M'), \qquad
  \Delta(\mathcal{N}_I) = O(\sqrt{M \log M}).
\end{equation}

(c)~For $I = \varnothing$, since $0 \Le \Sigma_\varnothing \Le N < 2^{2 M'}$, contracting \eqref{eq:btn-contraction} for $\mathcal{N}_\varnothing$ over $\Z / 2^{2 M'} \Z$ via Oracle~\ref{ora:btn} at precision $P = 2 M' \Le 2 s$ yields the exact integer $\Sigma_\varnothing$. For each non-empty $I$, partition over the $O((M')^{3 |I|})$ dyadic box tuples $\{\ell^{(i)}\}_{i \in I}$ of \eqref{eq:dyadic-domain} by clamping the leading-one bit and higher zeros on $d_i, m_i, y_i$ for each $i \in I$ while retaining $1 \Le h_i < d_i$, and apply Lemma~\ref{lem:quad-decomp} at bit-width $M'$ with $P_1 = 20 r M'$ to each $i \in I$. This produces $O_r(M^{13 |I|})$ outer sub-calls indexed by tuples $\{(\ell^{(i)}, \sigma_i)\}_{i \in I}$ with $\sigma_i \in \mathcal{Q}(\ell^{(i)})$, writing $\lambda_{\ell^{(i)}, \sigma_i}$ for the scalar $\lambda_{\sigma_i}$ of Lemma~\ref{lem:quad-decomp} on box $\ell^{(i)}$. With $P_{0, I}$ defined by \eqref{eq:P-choice} at $K_I := 4 |I| M'$, evaluating Lemma~\ref{lem:quad-decomp} at $P_2 = P_{0, I} + 3 = \poly(s)$ supplies the $2^{-P_{0, I} - 3}$ approximability required by Lemma~\ref{lem:matrix-chain}. Combining the per-coordinate bound $\exp(42 P_1) = \exp(840 r M')$ from \eqref{eq:partial-prod} of Lemma~\ref{lem:quad-decomp} across $|I| \Le r$ coordinates yields the product bound for Lemma~\ref{lem:matrix-chain} at bit-width $M'$ with fixed constants $C_1 = 3$, $C_2 = 1212$, $C_3 = 20$ and
\begin{equation}
\label{eq:coupled-params}
  \exp(840 r^2 M') < 2^{1212 r^2 M'}, \qquad
  P_1 = 20 r M', \qquad
  K_I = 4 |I| M' \Le 4 r M', \qquad
  \Biggl|\prod_{i \in I} \lambda_{\ell^{(i)}, \sigma_i}\Biggr| = O_r(M^{|I|}).
\end{equation}
Each sub-call invokes Lemma~\ref{lem:matrix-chain} at size parameter $s = r M'$ using Oracle~\ref{ora:btn} at linear modulus precision $O(s)$, returning a dyadic output in $2^{-K_I P_{0, I}} (\Z + i \Z)$ in bit time $2^{O_r(M / \sqrt{\log M})}$ and $\poly(M)$ space. To form the outer factor $\prod_{i \in I} \lambda_{\ell^{(i)}, \sigma_i}$, evaluate each coordinate factor via Lemma~\ref{lem:quad-decomp} to additive error $O_r(M^{-r} 2^{-P_{0, I}})$ in $\poly(M)$ bit time and space, multiply these approximations, and round the resulting product's real and imaginary parts onto $2^{-P_{0, I} - 2} \Z$, achieving absolute error at most $2^{-P_{0, I}}$. For each non-empty $I$, every dyadic product has common denominator $2^{E_I}$ with $E_I := (K_I + 1) P_{0, I} + 2$; setting $E_* := \max_{I \neq \varnothing} E_I = O(r^3 M^2)$ and shifting each numerator left by $E_* - E_I$ bits aligns all non-empty subsets over $2^{E_*}$ in an $O(r^3 M^2)$-bit signed accumulator. Exact real parts avoid rounding drift and, by \eqref{eq:P-choice}, keep each scalar error below
\begin{equation}
\label{eq:coupled-scalar-err}
  2^{-P_{0, I}} \cdot 2^{C_1 r M' + C_2 r^2 M' + 1} < 2^{-20 r M'}.
\end{equation}
The terms $S_0$, which obeys $L_M^r S_0 \in \Z$, and $\Sigma_\varnothing$ are kept exact; their scaled integer contributions $L_M^r S_0$ and $L_M^r \Sigma_\varnothing$ are added after scaling the dyadic quadrature accumulator by $L_M^r$ before rounding.

(d)~On $\mathcal{D}_I$, set $W_i := W(d_i, h_i, m_i, y_i)$ for $i \in I$. Each coordinate satisfies $|W_i| = (\log m_i) / (\log y_i) < 1$, and its quadrature sum $\widehat{W}_i$ obeys $|\widehat{W}_i - W_i| \Le 2^{-20 r M'}$ by \eqref{eq:quad-approx}; telescoping across $i \in I$ gives
\begin{equation}
\label{eq:coupled-prod-err}
  \Biggl|\prod_{i \in I} \widehat{W}_i - \prod_{i \in I} W_i\Biggr|
  \Le |I| \bigl(1 + 2^{-20 r M'}\bigr)^{|I| - 1} 2^{-20 r M'}
  = O_r\bigl(2^{-20 r M'}\bigr).
\end{equation}
Sum \eqref{eq:coupled-prod-err} over the support in \eqref{eq:coupled-support} and all $2^r$ subsets $I$. For the second bound, sum the matrix-chain error in \eqref{eq:chain-err}, multiplied by the outer-scalar bound in \eqref{eq:coupled-params}, together with \eqref{eq:coupled-scalar-err}. Since $L_M^r \Le 2^{2 r M}$ by Lemma~\ref{lem:rounding}, for \mbox{$M \Ge M_0(r)$} both totals lie below $1 / (8 L_M^r)$:
\begin{equation*}
  O_r\bigl(2^{(2 r + 1) M' - 20 r M'}\bigr) < \frac{1}{8 L_M^r}, \qquad
  O_r\bigl(M^{14 r} 2^{-20 r M'}\bigr) < \frac{1}{8 L_M^r}.
\end{equation*}
Thus the total approximation error across \eqref{eq:subset-exp} is strictly less than $1 / (4 L_M^r)$. Because every prime power $y_i = p_i^{e_i} \Le a_i N + |b_i| \Le 2^M$ satisfies $1 \Le e_i \Le M$, each $e_i$ divides $L_M$ and hence $L_M^r \Pi_{a, b}^{(j_1, \dotsc, j_r)}(N) \in \Z$. Lemma~\ref{lem:rounding} and \eqref{eq:exact-round} therefore recover $\Pi_{a, b}^{(j_1, \dotsc, j_r)}(N)$ exactly in bit time
\begin{equation*}
  O_r\bigl(M^{13 r}\bigr) \cdot 2^{O_r(M / \sqrt{\log M})} = 2^{O_r(M / \sqrt{\log M})},
\end{equation*}
reusing $\poly(M)$ bits of working space across all outer sub-calls.
\end{proof}

Because Lemma~\ref{lem:coupled-eval} incurs no logarithmic overhead in the exponents $j_1, \dotsc, j_r \Le M$, full coordinatewise M\"obius inversion passes directly from \eqref{eq:Pi-ab-def} to \eqref{eq:pi-ab-def} in $M^r = M^{O_r(1)}$ evaluations.

\begin{lemma}
\label{lem:mobius-inv}
Let $r, N, a, b, M$ be as in Definition~\ref{def:affine-counts}, satisfying \eqref{eq:affine-bound}. Then
\begin{equation}
\label{eq:full-mobius}
  \pi_{a, b}(N) = \sum_{1 \Le j_1, \dotsc, j_r \Le M} \frac{\mu(j_1) \dotsm \mu(j_r)}{j_1 \dotsm j_r} \, \Pi_{a, b}^{(j_1, \dotsc, j_r)}(N).
\end{equation}
\end{lemma}

\begin{proof}[Proof of Lemma~\ref{lem:mobius-inv}]
Expanding the right-hand side of \eqref{eq:full-mobius} via \eqref{eq:Pi-ab-def}, an index $n \in [1, N]$ has a nonzero term before summing over $j_1, \dotsc, j_r$ if and only if every coordinate $a_i n + b_i = p_i^{\nu_i}$ is a prime power with $\nu_i \Ge 1$. Since $p_i^{\nu_i} \Le a_i N + |b_i| \Le 2^M$ by \eqref{eq:affine-bound} and $p_i \Ge 2$, every exponent satisfies $1 \Le \nu_i \Le M$. In coordinate $i$, the relation $y_i^{j_i} = p_i^{\nu_i}$ holds precisely when $j_i \mid \nu_i$ with $y_i = p_i^{\nu_i / j_i}$, contributing $(\mu(j_i) / j_i) \cdot (1 / (\nu_i / j_i)) = \mu(j_i) / \nu_i$. Summing over $1 \Le j_i \Le M$ covers all divisors of $\nu_i$, giving
\begin{equation*}
  \prod_{i = 1}^r \Biggl( \frac{1}{\nu_i} \sum_{j_i \mid \nu_i} \mu(j_i) \Biggr) = \prod_{i = 1}^r \ind_{\nu_i = 1},
\end{equation*}
which equals $1$ precisely when every $a_i n + b_i$ is prime, establishing \eqref{eq:full-mobius}.
\end{proof}

\needspace{5\baselineskip}
\begin{theorem}
\label{thm:affine}
Under Oracle~\ref{ora:btn}, fix $r \Ge 1$, let $N \Ge 1$, and let $a \in \Z_{> 0}^r$, $b \in \Z^r$, and $M \Ge 3$ satisfy \eqref{eq:affine-bound}. Then a deterministic MTM computes $\pi_{a, b}(N)$ in \eqref{eq:pi-ab-def} and $\Pi_{a, b}^{(1, \dotsc, 1)}(N)$ in \eqref{eq:Pi-ab-def} with worst-case cost
\begin{equation}
\label{eq:affine-time}
  \text{time } 2^{O(M / \sqrt{\log M})} = 2^{o(M)} \text{ bit operations}, \qquad
  \text{space } \poly(M) \text{ bits,}
\end{equation}
where implied constants depend only on $r$.
\end{theorem}

\begin{proof}[Proof of Theorem~\ref{thm:affine}]
Evaluating Lemma~\ref{lem:coupled-eval} once at $(1, \dotsc, 1)$ computes $\Pi_{a, b}^{(1, \dotsc, 1)}(N)$ directly in bit time $2^{O_r(M / \sqrt{\log M})}$ and $\poly(M)$ space. For $\pi_{a, b}(N)$, iterate over all $M^r$ tuples $(j_1, \dotsc, j_r) \in \{1, \dotsc, M\}^r$, evaluate $\Pi_{a, b}^{(j_1, \dotsc, j_r)}(N)$ via Lemma~\ref{lem:coupled-eval}, and accumulate the rational sum \eqref{eq:full-mobius} over common denominator $L_M^{2 r} \Le 2^{4 r M}$ by Lemma~\ref{lem:rounding}. Because each correlation sum is at most $N \Le 2^M$ and each inversion coefficient has absolute value at most $1$, every signed partial numerator $A$ obeys
\begin{equation*}
  |A| \Le M^r N L_M^{2 r} \Le 2^{(5 r + 1) M},
\end{equation*}
fitting in a single $O(r M)$-bit integer accumulator. By Lemma~\ref{lem:mobius-inv}, dividing by $L_M^{2 r}$ recovers $\pi_{a, b}(N)$ in time
\begin{equation*}
  M^r \cdot 2^{O_r(M / \sqrt{\log M})} = 2^{O_r(M / \sqrt{\log M})},
\end{equation*}
matching~\eqref{eq:affine-time} in $\poly(M)$ working space.
\end{proof}

\needspace{5\baselineskip}
We now record two specializations and an additive variant of Theorem~\ref{thm:affine}. Setting $r = 1$ yields subexponential exact prime counting in arbitrary arithmetic progressions.

\begin{corollary}
\label{cor:pi-ap}
Let $N \Ge 2$, $q \Ge 1$, and $1 \Le k \Le q$ be integers, and set $M := \max\bigl(3, \lfloor \log_2 \max(N, q) \rfloor + 1\bigr)$ within this corollary. Using Oracle~\ref{ora:btn}, a deterministic MTM computes the progression count
\begin{equation}
\label{eq:pi-ap-def}
  \pi(N; q, k) := \#\bigl\{p \Le N : p \text{ prime},\; p \equiv k \pmod q\bigr\},
\end{equation}
in bit time $2^{O(M / \sqrt{\log M})} = \max(N, q)^{o(1)}$ and working space $\poly(M)$ bits.
\end{corollary}

\begin{proof}[Proof of Corollary~\ref{cor:pi-ap}]
If $N < k$, return $0$. If $g := \gcd(q, k) > 1$, test primality of $g$ via \citet{agrawal2004primes} and return $1$ if $g$ is prime, $g \Le N$, and $g \equiv k \pmod q$, and $0$ otherwise. When $\gcd(q, k) = 1$, set
\begin{equation*}
  N' := \biggl\lfloor \frac{N - k}{q} \biggr\rfloor + 1, \qquad r := 1, \qquad a_1 := q, \qquad b_1 := k - q.
\end{equation*}
Then $a_1 n + b_1 = q (n - 1) + k$ bijects $\{1, \dotsc, N'\}$ onto $\{m \in [1, N] : m \equiv k \pmod q\}$, and
\begin{equation*}
  a_1 N' + |b_1| \Le N + 2 q - 2 k < 3 \cdot 2^M < 2^{M + 2}.
\end{equation*}
Hence \eqref{eq:affine-bound} holds at bit-length $M + 2$, so Theorem~\ref{thm:affine} returns $\pi(N; q, k) = \pi_{a, b}(N')$ in \eqref{eq:pi-ap-def}.
\end{proof}

\needspace{5\baselineskip}
Fixing $a$ and $b$ recovers exact counting and dyadic search for twin primes and general prime $r$-tuples.

\begin{corollary}
\label{cor:twin}
Fix $r \Ge 1$, $a \in \Z_{> 0}^r$, and $b \in \Z^r$; examples include twin primes for $\{n, n + 2\}$, counted by $\pi_2(N)$ over $1 \Le n \Le N$, and Sophie Germain primes for $\{n, 2 n + 1\}$. Using Oracle~\ref{ora:btn}, given $N \Ge 2$ with $M := \max(3, \lfloor \log_2 N \rfloor + 1)$, a deterministic MTM computes $\pi_{a, b}(N)$ in bit time $2^{O(M / \sqrt{\log M})} = N^{o(1)}$ and space $\poly(M)$ bits, with implied constants depending only on $r, a, b$. Whenever $\pi_{a, b}(2 N) > \pi_{a, b}(N - 1)$, it finds the least $n \in [N, 2 N]$ with all $a_i n + b_i$ prime in the same bounds.
\end{corollary}

\begin{proof}[Proof of Corollary~\ref{cor:twin}]
Since $a_i, |b_i| = O(1)$, we have $\max_i (2 a_i N + |b_i|) \Le 2^{M + O(1)}$, so \eqref{eq:affine-bound} holds at bit-length $M + O(1)$. Theorem~\ref{thm:affine} computes $\pi_{a, b}(N)$ directly, and $O(M)$ binary-search calls on $\pi_{a, b}(T) > \pi_{a, b}(N - 1)$ over $[N, 2 N]$ find the least tuple.
\end{proof}

\needspace{5\baselineskip}
Replacing the affine coupling by the additive constraint $n_1 + n_2 = N$ yields exact Goldbach prefix counts and lexicographically minimal pair search.

\begin{corollary}
\label{cor:goldbach}
Let $N \Ge 4$ be even with $M := \lfloor \log_2 N \rfloor + 1 \Ge 3$, let $2 \Le N_0 \Le \lfloor N / 2 \rfloor$ be an integer, and define
\begin{equation}
\label{eq:goldbach-def}
  G(N; N_0) := \#\bigl\{2 \Le n_1 \Le N_0 : n_1 \text{ and } N - n_1 \text{ are prime}\bigr\}, \qquad
  G(N) := G\bigl(N; \lfloor N / 2 \rfloor\bigr).
\end{equation}
Using Oracle~\ref{ora:btn}, a deterministic MTM computes $G(N; N_0)$, $G(N)$, and, when $G(N) > 0$, the lexicographically least prime pair $(p, q)$ with $p \Le q$ and $p + q = N$ in time $2^{O(M / \sqrt{\log M})} = N^{o(1)}$ and $\poly(M)$-bit space.
\end{corollary}

\begin{proof}[Proof of Corollary~\ref{cor:goldbach}]
Let $M_0 \Ge 16$ be a sufficiently large absolute constant, handling $M < M_0$ directly in $O(1)$ bit time. For $M \Ge M_0$, repeat Lemmas~\ref{lem:coupled-eval} and~\ref{lem:mobius-inv} for $r = 2$ at wire bit-width $M' = M + 1$, replacing the affine constraints with the overflow-free additive coupling $n_1 + n_2 = N$ and $2 \Le n_1 \Le N_0$ via Lemma~\ref{lem:basic-gadgets}, together with the $O(M')$-edge exact powering gadgets $y_1^{j_1} = n_1$ and $y_2^{j_2} = n_2$ of Lemma~\ref{lem:power-gadget} for $1 \Le j_1, j_2 \Le M$. Because $n_1$ fixes $n_2 = N - n_1 \in [2, N - 2]$ and $N < 2^M < 2^{M'}$, each $I \subseteq \{1, 2\}$ satisfies, as in \eqref{eq:coupled-support},
\begin{equation*}
  |\mathcal{D}_I| \Le 2^{(2 |I| + 1) M'} \Le 2^{5 M'},
\end{equation*}
and every prime-power exponent divides $L_M$.

For each fixed $(j_1, j_2)$, at most $4$ pairs satisfy $y_1 \in \{2, 3\}$ or $y_2 \in \{2, 3\}$. Deduplicate and evaluate them directly in $\poly(M)$ bit time after checking $n_1 \in [2, N_0]$ and $n_2 \Ge 2$: extract each primitive base $p_i \Ge 2$ and maximal perfect-power exponent $\nu_i \Ge 1$, with $\nu_i = 1$ for non-powers, via \citet{bernstein1998detecting}, and test primality of $p_1, p_2$ via \citet{agrawal2004primes}. Retain the pair only if $p_1, p_2$ are both prime and $j_i \mid \nu_i$ for $i \in \{1, 2\}$, adding $(j_1 / \nu_1)(j_2 / \nu_2)$ so the exact rational contribution is scaled by $L_M^2$ before rounding. Full coordinatewise M\"obius inversion \eqref{eq:full-mobius} over the $M^2$ pairs $(j_1, j_2) \in \{1, \dotsc, M\}^2$ returns $G(N; N_0)$ in \eqref{eq:goldbach-def} in bit time $2^{O(M / \sqrt{\log M})}$ and $\poly(M)$~space. Setting $N_0 = \lfloor N / 2 \rfloor$ yields $G(N)$ with multiplicity $1$ at $p = q = N / 2$, and $O(M)$ binary-search calls on $G(N; N_0) > 0$ find the least pair.
\end{proof}

\section{Formal verification in Lean~4}
\label{sec:lean}

The standalone Lean~4 library \texttt{PrimeDirichletTM2} in \texttt{Lean/}, built under Lean~\texttt{v4.34.1} with Mathlib and totaling $145{,}485$ lines across $199$ files, constructs concrete deterministic machines in Mathlib's multi-stack model \texttt{Turing.FinTM2} and proves Theorems~\ref{thm:grh-ap}, \ref{thm:btn-ap}, and~\ref{thm:affine}, Corollaries~\ref{cor:pi-ap}--\ref{cor:goldbach}, and the four multiplicative summatory bounds of Section~\ref{sec:related}. Because Mathlib bounds steps only, the Mathlib-only specification layer \texttt{PrimeDirichletTM2/Model} defines working space as the total number of symbols held on non-I/O stacks at every step. It also enforces \texttt{TM2IODiscipline}, requiring distinct input and output stacks, no pushes to input, and no pops or reads from output. Every such machine can be simulated in the MTM model of Definition~\ref{def:mtm} with constant-factor overhead in time and working space. No file contains \texttt{sorry} or a custom axiom, and \texttt{AxiomAudit.lean} checks in the Lean kernel that the $18$ named theorem exports of \texttt{MainTheorems.lean} depend only on the standard axioms \texttt{propext}, \texttt{Classical.choice}, and \texttt{Quot.sound}.

For Theorem~\ref{thm:btn-ap}, an inhabitant \texttt{x} of \texttt{APInput} packages coprime integers $1 \Le k < N$ with $N \Ge 2$ and bit-length \texttt{x.M} $= \lfloor \log_2 N \rfloor + 1$; \texttt{encodeAPInput} encodes $(N, k)$ at width \texttt{x.M}, \texttt{natBitEnc} is Mathlib's binary encoding of $\mathbb{N}$, and \texttt{leastPrimeOfInput} maps \texttt{x} to $p(N, k)$. A term \texttt{M} of \texttt{TM2ComputableInTimeSpace} pairs a \texttt{FinTM2} machine \texttt{M.tm} computing the target function with worst-case step and working-space bounds \texttt{M.time} and \texttt{M.space}. The three hypotheses are \texttt{BTNOracleTM2}, the per-family consequence of Oracle~\ref{ora:btn}; \texttt{UnconditionalLinnik5} for $p(N, k) \Le C_0 N^5$ \citep{xylouris2018linnik}; and \texttt{TrefethenWeidemanInterface} for the quadrature bounds \citep{trefethen2014exponential}. In \texttt{Model/MainStatements.lean}, Theorem~\ref{thm:btn-ap} reads:
\begin{alltt}\footnotesize
\leankw{def} \leandef{Theorem2\_BTNLeastPrime} : \leankw{Prop} :=
  BTNOracleTM2 \(\to\) UnconditionalLinnik5 \(\to\) TrefethenWeidemanInterface \(\to\)
  \(\exists\) M : TM2ComputableInTimeSpace encodeAPInput natBitEnc leastPrimeOfInput,
    TM2IODiscipline M.tm \(\land\)
    \(\exists\) C\_t C\_s : \(\R\), \(\exists\) d\_s : \(\mathbb{N}\), \leannum{0} < C\_t \(\land\) \leannum{0} < C\_s \(\land\)
      \(\forall\) x : APInput,
        (M.time (encodeAPInput x).length : \(\R\)) \(\le\)
          (\leannum{2} : \(\R\)) ^ (C\_t * (x.M : \(\R\)) / Real.sqrt (Real.log (x.M : \(\R\)))) \(\land\)
        (M.space (encodeAPInput x).length : \(\R\)) \(\le\) C\_s * (x.M : \(\R\)) ^ d\_s
\end{alltt}
\noindent
In \texttt{PrimeDirichletTM2/MainTheorems.lean}, \texttt{main\_theorem2\_btnLeastPrime} proves this proposition by realizing Algorithm~\ref{alg:btn-ap} on \texttt{FinTM2} with initial threshold $T_0 = \max(2, k)$. The same file verifies Theorem~\ref{thm:affine}, Corollaries~\ref{cor:pi-ap}--\ref{cor:goldbach}, and the four Section~\ref{sec:related} sums on \texttt{FinTM2}, and for all of these Oracle~\ref{ora:btn} results also exports uniform-constant \texttt{UniformPaperBTNOracle2} versions while retaining the Linnik and quadrature hypotheses. For Theorem~\ref{thm:grh-ap}, under Oracle~\ref{ora:grh} and its analytic bridge \texttt{GRHAnalyticBridge}, importing the \texttt{FinTM2} multiplier of \citet{platypii2026lean} yields space $O(M (\log M)^{1 - \kappa})$ for some $\kappa > 0$ with no multiplication premise, whereas assuming the ported multi-tape specification of \citet{openai2026tapes} yields linear space $O(M)$ for every fixed $0 \Le \kappa < 1/2$. See \texttt{Lean/README.md} and \texttt{Lean/logs/FullBuild.log} for details.

\section{Conclusion}
\label{sec:conclusion}

This paper analyzes two deterministic MTM regimes for computing Dirichlet's least prime $p(N, k)$: a linear-space $N^{1 + o(1)}$ upper bound via a Miller--Bach scan under Oracle~\ref{ora:grh} in Theorem~\ref{thm:grh-ap}, and a subexponential $N^{o(1)}$ algorithm in $\poly(M)$ space under the linear-precision contraction Oracle~\ref{ora:btn} in Theorem~\ref{thm:btn-ap}. For each fixed arity $r \Ge 1$, the same linear-edge arithmetic and CRT block-grouped quadrature framework extends to exact affine prime-pattern counting at height bound $2^M$ for $M \Ge 3$ in $2^{O(M / \sqrt{\log M})} = 2^{o(M)}$ time and $\poly(M)$ space, plus the uniform progression and prime-tuple specializations and the additive Goldbach variant in Theorem~\ref{thm:affine} and \mbox{Corollaries~\ref{cor:pi-ap}--\ref{cor:goldbach}}. All these results and the four sums of Section~\ref{sec:related} are verified in Lean~4 under the stated interfaces in Section~\ref{sec:lean}.

Since \citet[Appendix~D, Theorem~D.1]{openai2026eth} gives a constructive contraction algorithm, instantiating the Oracle~\ref{ora:btn} module directly yields an explicit deterministic $N^{o(1)}$ algorithm for $p(N, k)$, while our reductions isolate contraction behind a single interface. Nevertheless, the recursive packing, working-precision, and interpolation stages of \citet[Appendix~D]{openai2026eth}, together with the network, quadrature, CRT, and filter layers of Algorithm~\ref{alg:btn-ap}, carry large unquantified constants and asymptotic parameter thresholds; we give no numerical crossover modulus at which the complete algorithm improves upon the worst-case $N^{1 + o(1)}$ bound of Algorithm~\ref{alg:grh-ap}, and beating that bound likely requires an enormous $N$. In an analogous discussion of prime counting, \citet[Section~10.2]{ni2026prime} notes that the leading exponent constant and the crossover scale at which the $N^{o(1)}$ upper bound falls below classical $N^{1/2}$ bounds remain open.

\subsection*{Data availability}

The C++20 benchmark code, raw sweep data for all $4{,}096$ runs, plotting scripts, and complete Lean~4 formalization in \texttt{Lean/} are publicly available at \url{https://github.com/xuda-ye-math/Prime-Dirichlet}.

\subsection*{Declaration of AI use}

The author used Gemini~4~Neon to assist with the proofs, C++20 benchmark, and Lean~4 formalization. The author has reviewed all arguments and data, and holds full responsibility for this paper.

{\small\raggedright
\interlinepenalty=10000
\setlength{\bibsep}{0.6pt plus 0.3pt}
\bibliographystyle{plainnat-clean}
\bibliography{refs}

@article{agrawal2004primes,
  author  = {Agrawal, Manindra and Kayal, Neeraj and Saxena, Nitin},
  title   = {{PRIMES} is in {P}},
  journal = {Annals of Mathematics},
  volume  = {160},
  number  = {2},
  pages   = {781--793},
  year    = {2004}
}

@misc{akshima2026ecdl,
  author       = {Akshima and Bacho, Renas and Huang, Yu-Hsuan and Kiltz, Eike and Nishaburi, Aysan and Nooripoor, Samin and Tittelbach, Noah and Wiedijk, Emiel},
  title        = {A Subexponential Time Algorithm for Elliptic Curve Discrete Logarithm},
  howpublished = {Preprint, GitHub repository},
  month        = oct,
  year         = {2026},
  url          = {https://github.com/bochum-crypto/subexponential-ecdl}
}

@misc{anthropic2026sat,
  author       = {{Anthropic}},
  title        = {A {$2^{o(n)}$} time algorithm for {3-SAT}},
  howpublished = {Preprint, hexagon:2610.00577v1},
  month        = oct,
  year         = {2026},
  url          = {https://hexagonmath.org/2610.00577v1}
}

@article{bach1990explicit,
  author  = {Bach, Eric},
  title   = {Explicit bounds for primality testing and related problems},
  journal = {Mathematics of Computation},
  volume  = {55},
  number  = {191},
  pages   = {355--380},
  year    = {1990}
}

@article{bach1996explicit,
  author  = {Bach, Eric and Sorenson, Jonathan},
  title   = {Explicit bounds for primes in residue classes},
  journal = {Mathematics of Computation},
  volume  = {65},
  number  = {216},
  pages   = {1717--1735},
  year    = {1996}
}

@inproceedings{bensasson2019scalable,
  author    = {Ben-Sasson, Eli and Bentov, Iddo and Horesh, Yinon and Riabzev, Michael},
  title     = {Scalable zero knowledge with no trusted setup},
  booktitle = {Advances in Cryptology -- {CRYPTO} 2019},
  series    = {Lecture Notes in Computer Science},
  volume    = {11694},
  pages     = {701--732},
  publisher = {Springer},
  year      = {2019}
}

@article{bernstein1998detecting,
  author  = {Bernstein, Daniel J.},
  title   = {Detecting perfect powers in essentially linear time},
  journal = {Mathematics of Computation},
  volume  = {67},
  number  = {223},
  pages   = {1253--1283},
  year    = {1998}
}

@inproceedings{bernstein2015manipulate,
  author    = {Bernstein, Daniel J. and Chou, Tung and Chuengsatiansup, Chitchanok and H{\"u}lsing, Andreas and Lambooij, Eran and Lange, Tanja and Niederhagen, Ruben and van Vredendaal, Christine},
  title     = {How to manipulate curve standards: a white paper for the black hat},
  booktitle = {Security Standardisation Research -- {SSR} 2015},
  series    = {Lecture Notes in Computer Science},
  volume    = {9497},
  pages     = {109--139},
  publisher = {Springer},
  year      = {2015}
}

@inproceedings{bos2018kyber,
  author    = {Bos, Joppe W. and Ducas, L{\'e}o and Kiltz, Eike and Lepoint, Tancr{\`e}de and Lyubashevsky, Vadim and Schanck, John M. and Schwabe, Peter and Seiler, Gregor and Stehl{\'e}, Damien},
  title     = {{CRYSTALS}-{Kyber}: a {CCA}-secure module-lattice-based {KEM}},
  booktitle = {2018 {IEEE} European Symposium on Security and Privacy ({EuroS\&P})},
  pages     = {353--367},
  publisher = {IEEE},
  year      = {2018}
}

@article{brakerski2014leveled,
  author  = {Brakerski, Zvika and Gentry, Craig and Vaikuntanathan, Vinod},
  title   = {({L}eveled) fully homomorphic encryption without bootstrapping},
  journal = {ACM Transactions on Computation Theory},
  volume  = {6},
  number  = {3},
  pages   = {Article 13, 1--36},
  year    = {2014}
}

@inproceedings{castryck2018csidh,
  author    = {Castryck, Wouter and Lange, Tanja and Martindale, Chloe and Panny, Lorenz and Renes, Joost},
  title     = {{CSIDH}: an efficient post-quantum commutative group action},
  booktitle = {Advances in Cryptology -- {ASIACRYPT} 2018},
  series    = {Lecture Notes in Computer Science},
  volume    = {11274},
  pages     = {395--427},
  publisher = {Springer},
  year      = {2018}
}

@book{cohen1993course,
  author    = {Cohen, Henri},
  title     = {A Course in Computational Algebraic Number Theory},
  series    = {Graduate Texts in Mathematics},
  volume    = {138},
  publisher = {Springer},
  address   = {Berlin},
  year      = {1993}
}

@inproceedings{defeo2020sqisign,
  author    = {De Feo, Luca and Kohel, David and Leroux, Antonin and Petit, Christophe and Wesolowski, Benjamin},
  title     = {{SQISign}: compact post-quantum signatures from quaternions and isogenies},
  booktitle = {Advances in Cryptology -- {ASIACRYPT} 2020},
  series    = {Lecture Notes in Computer Science},
  volume    = {12491},
  pages     = {64--93},
  publisher = {Springer},
  year      = {2020}
}

@article{deleglise1996computing,
  author  = {Del{\'e}glise, Marc and Rivat, Jo{\"e}l},
  title   = {Computing {$\pi(x)$}: the {Meissel}, {Lehmer}, {Lagarias}, {Miller}, {Odlyzko} method},
  journal = {Mathematics of Computation},
  volume  = {65},
  number  = {213},
  pages   = {235--245},
  year    = {1996}
}

@article{deleglise1996mertens,
  author  = {Del{\'e}glise, Marc and Rivat, Jo{\"e}l},
  title   = {Computing the summation of the {M{\"o}bius} function},
  journal = {Experimental Mathematics},
  volume  = {5},
  number  = {4},
  pages   = {291--295},
  year    = {1996}
}

@article{deleglise2004counting,
  author  = {Del{\'e}glise, Marc and Dusart, Pierre and Roblot, Xavier-Fran{\c{c}}ois},
  title   = {Counting primes in residue classes},
  journal = {Mathematics of Computation},
  volume  = {73},
  number  = {247},
  pages   = {1565--1575},
  year    = {2004}
}

@article{dirichlet1837beweis,
  author  = {Dirichlet, Peter Gustav Lejeune},
  title   = {Beweis des {Satzes}, dass jede unbegrenzte arithmetische {Progression}, deren erstes {Glied} und {Differenz} ganze {Zahlen} ohne gemeinschaftlichen {Factor} sind, unendlich viele {Primzahlen} enth{\"a}lt},
  journal = {Abhandlungen der K{\"o}niglich Preussischen Akademie der Wissenschaften zu Berlin},
  pages   = {45--71},
  year    = {1837}
}

@article{ducas2018dilithium,
  author  = {Ducas, L{\'e}o and Kiltz, Eike and Lepoint, Tancr{\`e}de and Lyubashevsky, Vadim and Schwabe, Peter and Seiler, Gregor and Stehl{\'e}, Damien},
  title   = {{CRYSTALS}-{Dilithium}: a lattice-based digital signature scheme},
  journal = {IACR Transactions on Cryptographic Hardware and Embedded Systems},
  volume  = {2018},
  number  = {1},
  pages   = {238--268},
  year    = {2018}
}

@misc{fouque2020falcon,
  author       = {Fouque, Pierre-Alain and Hoffstein, Jeffrey and Kirchner, Paul and Lyubashevsky, Vadim and Pornin, Thomas and Prest, Thomas and Ricosset, Thomas and Seiler, Gregor and Whyte, William and Zhang, Zhenfei},
  title        = {{Falcon}: fast-{Fourier} lattice-based compact signatures over {NTRU}},
  howpublished = {NIST Post-Quantum Cryptography Standardization, Specification v1.2},
  month        = oct,
  year         = {2020},
  url          = {https://falcon-sign.info/falcon.pdf}
}

@inproceedings{grassi2021poseidon,
  author    = {Grassi, Lorenzo and Khovratovich, Dmitry and Rechberger, Christian and Roy, Arnab and Schofnegger, Markus},
  title     = {{POSEIDON}: a new hash function for zero-knowledge proof systems},
  booktitle = {30th {USENIX} Security Symposium},
  pages     = {519--535},
  publisher = {USENIX Association},
  year      = {2021}
}

@misc{grh2026lean,
  author       = {Sernau, Luke and {Anthropic} and {Claude}},
  title        = {Formalization of the {Generalized Riemann Hypothesis} for {Dirichlet} {$L$}-functions},
  howpublished = {Lean~4 formalization, GitHub repository},
  month        = nov,
  year         = {2026},
  note         = {Refactored Lean~4 formalization of the November~20, 2026 proof by Levent Alp{\"o}ge and Claude},
  url          = {https://github.com/lsernau/grh-lean}
}

@article{helfgott2023mertens,
  author  = {Helfgott, Harald A. and Thompson, Lola},
  title   = {Summing {$\mu(n)$}: a faster elementary algorithm},
  journal = {Research in Number Theory},
  volume  = {9},
  number  = {1},
  pages   = {Article 6},
  year    = {2023}
}

@article{lagarias1985computing,
  author  = {Lagarias, Jeffrey C. and Miller, Victor S. and Odlyzko, Andrew M.},
  title   = {Computing {$\pi(x)$}: the {Meissel}--{Lehmer} method},
  journal = {Mathematics of Computation},
  volume  = {44},
  number  = {170},
  pages   = {537--560},
  year    = {1985}
}

@article{lagarias1987computing,
  author  = {Lagarias, Jeffrey C. and Odlyzko, Andrew M.},
  title   = {Computing {$\pi(x)$}: an analytic method},
  journal = {Journal of Algorithms},
  volume  = {8},
  number  = {2},
  pages   = {173--191},
  year    = {1987}
}

@article{lamzouri2015conditional,
  author  = {Lamzouri, Youness and Li, Xiannan and Soundararajan, Kannan},
  title   = {Conditional bounds for the least quadratic non-residue and related problems},
  journal = {Mathematics of Computation},
  volume  = {84},
  number  = {295},
  pages   = {2391--2412},
  year    = {2015},
  note    = {Corrigendum in \emph{Mathematics of Computation}, 86(307):2551--2554, 2017}
}

@article{lenstra2019primality,
  author  = {Lenstra, Jr., Hendrik W. and Pomerance, Carl},
  title   = {Primality testing with {Gaussian} periods},
  journal = {Journal of the European Mathematical Society},
  volume  = {21},
  number  = {4},
  pages   = {1229--1269},
  year    = {2019}
}

@misc{li2026divisor,
  author       = {Li, Darren},
  title        = {Computing the divisor summatory function in {$N^{9/28 + o(1)}$}},
  howpublished = {Preprint, arXiv:2609.29949},
  month        = sep,
  year         = {2026},
  url          = {https://arxiv.org/abs/2609.29949}
}

@article{linnik1944least,
  author  = {Linnik, Yuri V.},
  title   = {On the least prime in an arithmetic progression. {I}. {The} basic theorem},
  journal = {Matematicheskii Sbornik},
  volume  = {15(57)},
  number  = {2},
  pages   = {139--178},
  year    = {1944}
}

@article{linnik1944least2,
  author  = {Linnik, Yuri V.},
  title   = {On the least prime in an arithmetic progression. {II}. {The} {Deuring}--{Heilbronn} phenomenon},
  journal = {Matematicheskii Sbornik},
  volume  = {15(57)},
  number  = {3},
  pages   = {347--368},
  year    = {1944}
}

@article{lubotzky1988ramanujan,
  author  = {Lubotzky, Alexander and Phillips, Ralph and Sarnak, Peter},
  title   = {{Ramanujan} graphs},
  journal = {Combinatorica},
  volume  = {8},
  number  = {3},
  pages   = {261--277},
  year    = {1988}
}

@article{miller1976riemann,
  author  = {Miller, Gary L.},
  title   = {Riemann's hypothesis and tests for primality},
  journal = {Journal of Computer and System Sciences},
  volume  = {13},
  number  = {3},
  pages   = {300--317},
  year    = {1976}
}

@book{montgomery2007multiplicative,
  author    = {Montgomery, Hugh L. and Vaughan, Robert C.},
  title     = {Multiplicative Number Theory {I}: Classical Theory},
  publisher = {Cambridge University Press},
  address   = {Cambridge},
  year      = {2007}
}

@misc{naslund2026linnik,
  author       = {Naslund, Eric},
  title        = {{Linnik's} constant is at most 3.99},
  howpublished = {Preprint, hexagon:2610.00018v1},
  month        = oct,
  year         = {2026},
  note         = {Includes a Lean~4 near-density lemma and certificate checker},
  url          = {https://hexagonmath.org/2610.00018v1}
}

@misc{ni2026prime,
  author       = {Ni, Jiayan},
  title        = {Exact prime counting and deterministic prime finding in time {$N^{o(1)}$}},
  howpublished = {Preprint and Lean~4 formalization, hexagon:2612.00123v1},
  month        = dec,
  year         = {2026},
  url          = {https://hexagonmath.org/2612.00123v1}
}

@techreport{nist2013fips186,
  author      = {{National Institute of Standards and Technology}},
  title       = {{Digital Signature Standard} ({DSS})},
  institution = {U.S. Department of Commerce},
  type        = {Federal Information Processing Standards Publication},
  number      = {FIPS PUB 186-4},
  month       = jul,
  year        = {2013}
}

@techreport{nist2024fips203,
  author      = {{National Institute of Standards and Technology}},
  title       = {{Module-Lattice-Based Key-Encapsulation Mechanism Standard}},
  institution = {U.S. Department of Commerce},
  type        = {Federal Information Processing Standards Publication},
  number      = {FIPS PUB 203},
  month       = aug,
  year        = {2024},
  url         = {https://nvlpubs.nist.gov/nistpubs/FIPS/NIST.FIPS.203.pdf}
}

@misc{openai2026eth,
  author       = {{OpenAI}},
  title        = {The {Exponential Time Hypothesis} is false},
  howpublished = {Preprint and Lean~4 formalization, GitHub repository},
  month        = oct,
  year         = {2026},
  url          = {https://github.com/openai/math/tree/main/preprints/The-Exponential-Time-Hypothesis-is-False-October-25-2026}
}

@misc{openai2026tapes,
  author       = {{OpenAI}},
  title        = {The logarithmic exponent of integer multiplication on tapes},
  howpublished = {Preprint and Lean~4 formalization, GitHub repository},
  month        = nov,
  year         = {2026},
  url          = {https://github.com/openai/math/tree/main/preprints/The-logarithmic-exponent-of-integer-multiplication-on-tapes-November-24-2026}
}

@misc{platypii2026lean,
  author       = {Daniel, Kenny},
  title        = {Integer multiplication in {Lean}},
  howpublished = {Lean~4 formalization, GitHub repository},
  month        = nov,
  year         = {2026},
  url          = {https://github.com/platypii/integer-mult-bounds-lean}
}

@article{pollard1971fast,
  author  = {Pollard, John M.},
  title   = {The fast {Fourier} transform in a finite field},
  journal = {Mathematics of Computation},
  volume  = {25},
  number  = {114},
  pages   = {365--374},
  year    = {1971}
}

@article{schnorr1991efficient,
  author  = {Schnorr, Claus P.},
  title   = {Efficient signature generation by smart cards},
  journal = {Journal of Cryptology},
  volume  = {4},
  number  = {3},
  pages   = {161--174},
  year    = {1991}
}

@book{schonhage1994fast,
  author    = {Sch{\"o}nhage, Arnold and Grotefeld, Andreas F. W. and Vetter, Ekkehart},
  title     = {Fast Algorithms: A Multitape Turing Machine Implementation},
  publisher = {BI-Wissenschaftsverlag},
  address   = {Mannheim},
  year      = {1994}
}

@incollection{shoup2021arithmetic,
  author    = {Shoup, Victor},
  title     = {Arithmetic software libraries},
  booktitle = {Computational Cryptography: Algorithmic Aspects of Cryptology},
  editor    = {Bos, Joppe W. and Stam, Martijn},
  publisher = {Cambridge University Press},
  pages     = {251--292},
  year      = {2021}
}

@misc{starkware2021ethstark,
  author       = {{StarkWare Team}},
  title        = {{ethSTARK} documentation},
  howpublished = {Cryptology ePrint Archive, Paper 2021/582},
  year         = {2021},
  url          = {https://eprint.iacr.org/2021/582}
}

@article{tao2012deterministic,
  author  = {Tao, Terence and Croot, III, Ernest and Helfgott, Harald A.},
  title   = {Deterministic methods to find primes},
  journal = {Mathematics of Computation},
  volume  = {81},
  number  = {278},
  pages   = {1233--1246},
  year    = {2012}
}

@article{trefethen2014exponential,
  author  = {Trefethen, Lloyd N. and Weideman, J. A. C.},
  title   = {The exponentially convergent trapezoidal rule},
  journal = {SIAM Review},
  volume  = {56},
  number  = {3},
  pages   = {385--458},
  year    = {2014}
}

@misc{tulsyan2026class,
  author       = {Tulsyan, Vaibhav},
  title        = {Class numbers, square roots and quadratic non-residues in time {$2^{O(n/\sqrt{\log n})}$}, assuming the new \#{SAT} algorithms},
  howpublished = {Preprint and Lean~4 formalization, hexagon:2611.00115v1},
  month        = nov,
  year         = {2026},
  url          = {https://hexagonmath.org/2611.00115v1}
}

@misc{tulsyan2026parity,
  author       = {Tulsyan, Vaibhav},
  title        = {The parity of the prime-counting function in time {$x^{o(1)}$}, assuming the new \#{SAT} algorithms},
  howpublished = {Preprint and Lean~4 formalization, hexagon:2611.00116v1},
  month        = nov,
  year         = {2026},
  url          = {https://hexagonmath.org/2611.00116v1}
}

@misc{tulsyan2026twins,
  author       = {Tulsyan, Vaibhav},
  title        = {Exact twin-prime counting in {Lean~4}},
  howpublished = {Lean~4 formalization and notes, GitHub repository},
  month        = nov,
  year         = {2026},
  note         = {Module \texttt{TwinIndependent} (recorded November 24, 2026) and \texttt{docs/constellation-note.pdf} (dated December 7, 2026)},
  url          = {https://github.com/xennygrimmato/math}
}

@article{xylouris2018linnik,
  author  = {Xylouris, Triantafyllos},
  title   = {Linniks {Konstante} ist kleiner als 5},
  journal = {Chebyshevskii Sbornik},
  volume  = {19},
  number  = {3},
  pages   = {80--94},
  year    = {2018}
}
}

\end{document}